\documentclass[12pt]{article}

\def\edo{\end{document}}

\usepackage{amsmath, amsthm, amscd, amsfonts, amssymb}

\newtheorem{theorem}{Theorem}[section]
\newtheorem{proposition}[theorem]{Proposition}
\newtheorem{claim}{Claim}

\newtheorem{corollary}[theorem]{Corollary}
\newtheorem{lemma}[theorem]{Lemma}
\newtheorem{definition}[theorem]{Definition}

\newtheorem{remark}[theorem]{Remark}

\usepackage[usenames,dvipsnames]{color}

\def\divv{{\rm div }}
\def\loc{_{\rm loc}}
\def\rrd{{\mathbb{R}^d}}

\def\calf{{\mathcal{F}}}
\def\calm{{\mathcal{M}}}

\def\calo{{\mathcal{O}}}

\def\cald{{\mathcal{D}}}
\def\calx{{\mathcal{X}}}

\def\call{{\mathcal{L}}}

\def\calv{{\mathcal{V}}}

\def\calp{{\mathcal{P}}}

\def\vsp{\vspace*{1,5mm}\\ }
\def\bk{\bigskip }
\def\mk{\medskip }
\def\sk{\smallskip }
\def\n{\noindent }
\def\dd{\displaystyle}

\def\barr{\begin{array}}
\def\earr{\end{array}}

\def\bit{\begin{itemize}}
\def\eit{\end{itemize}}

\def\FP{Fokker--Planck}

\def\1{^{-1}}

\def\nn{{\mathbb{N}}}
\def\PP{{\mathbb{P}}}
\def\rr{{\mathbb{R}}}
\def\9{{\infty}}
\def\lbb{{\lambda}}
\def\wt{\widetilde}
\def\ov{\overline}
\def\vf{{\varphi}}
\def\oo{{\omega}}
\def\ooo{{\Omega}}
\def\pp{{\partial}}
\def\vp{{\varepsilon}}

\def\ff{\forall }
\def\({\left(}
\def\){\right)}
\def\<{\left<}
\def\>{\right>}

\def\nfp{non\-linear Fokker--Planck}
\def\fpe{Fokker--Planck equation}
\def\nfpe{non\-linear Fokker--Planck equation}
\def\fpes{Fokker--Planck equations}
\def\nfpes{non\-linear Fokker--Planck equations}
\def\mkv{McKean--Vlasov}

\title{Large time behaviour of solutions to nonlinear \FP\ equations and the convergence to~equilibrium} 
\author{Viorel Barbu\thanks{Octav Mayer Institute of Mathematics of  Romanian Academy, Ia\c si, Romania.}
\and 
Michael Röckner\footnote{Faculty of Mathematics, Bielefeld University, 33615 Bielefeld, Germany and Academy of Mathematics and System Sciences, CAS, Beijing, China.}}
\date{}

\begin{document}
\maketitle

\vspace*{-3mm}
\begin{abstract}
\n This work is concerned with the convergence to equilibrium of solutions to the nonlinear \FP\ equation\vspace*{-2mm}
$$\frac{\pp u}{\pp t}-\Delta\beta(u)+\divv(Db(u)u)=0,\ u(0,x)=u_0(x),\ t\ge0,\ x\in\rrd,\vspace*{-2mm}$$ where $d\ge2$,  $\beta:\rr\to\rr$ is a monotonically increasing function and the\break drift term $D:\rrd\to\rrd$ is bounded, ${\rm div}\,D\ge0$ on $\rrd$, $D(x)\cdot x<-\alpha_0|x|$, for some $\alpha_0>0$, and all $x$ outside a  ball of $\rrd$ of a large enough radius.  If $u_0$ is a probability density on $\rrd$ such that $u_0\in L^\9$, $u_0\exp(\alpha|x|)\in L^1(\rrd)$, then, under appropriate conditions on ${\alpha},\beta$, $D$ and $b:\rr\to\rr$, the solution $u=u(t,x)$ is convergent in $L^1(\rrd)$ for $t\to\9$ to a stationary probability density solution $u_\9$ to the above nonlinear \FP\ equation. This can be interpreted as an $H$-theorem type result for the above \fpe. %, while the solution $u_\9$ can be viewed as a non-Gaussian probability distribution. 
The main novelty here is that the drift term $D$ is not a gradient function -- the corresponding \FP\ semigroup $t\to u(t)$ is not a gradient flow, and so the standard techniques based on interpretation of entropy as a Lyapunov function are not applicable. As a consequence, existence and uniqueness of stationary solutions to the corresponding McKean--Vlasov stochastic differential equations are proved.\mk\\
{\bf Keyworkds:} 
\FP\ equation, McKean--Vlasov SDE, mild solution, $H$-Theorem.
\end{abstract}
 \newpage

\section{Introduction}\label{s1}
Herein, we consider the \nfpe\ (NFPE)
\begin{equation}\label{e1.1}
\barr{ll}
\dd\frac{\pp}{\pp t}u(t,x)-\Delta\beta(u(t,x))+\divv(D(x)b(u(t,x))u(t,x))=0,\\\hfill (t,x)\in(0,\9)\times\rrd,\\
u(0,x)=u_0(x),\ x\in\rrd,\earr 
\end{equation} 
where $\beta:\rr\to\rr$ is a monotonically increasing function, $D\in L^\9(\rrd;\rrd)$  and $b\in C(\rr)$. Under appropriate conditions on $\beta,b$ and $D$ for each $u_0\in L^1(\rrd)$, the Cauchy problem \eqref{e1.1} has a unique solution $u:[0,\9)\to L^1(\rrd)$ in a weak sense to be made precise later on. (See, also, \cite{4}--\cite{9}, \cite{12a}.) In Section~\ref{s2}, we shall present such an existence result for \eqref{e1.1}, Theorem \ref{t2.2}, under Hypotheses (i)--(iii) below which covers the general case of initial data $u_0$ in $L^1(\rrd)$. For  initial data $u_0\in L^1(\rrd)\cap L^\9(\rrd)$, such a result follows under a more general set of Hypotheses (k)--(kkk) (Theorem \ref{t2.5}). Moreover, if $u_0$ is a probability density, then so is $u(t,\cdot)$ for all $t\ge0$ and the mapping $t\to u(t,\cdot)=S(t)u_0$ is a continuous semigroup of contractions in the space $L^1(\rrd)$, which leaves invariant the space $\calp$ of probability densities on $\rrd$. We shall refer in the following to the semigroup   $S(t)$ as the \nfp\ flow associated with the NFPE, which plays a central role in the description of anomalous diffusion processes and, in particular, of  particle transport dynamic{s} in disordered media. %This equation describes the dynamics of the density $u(t,x)$ of a set of particles, where $x$ is a point  of $d$-dimensional space $\rrd$. 
(See, e.g., \cite{16}, \cite{17}, \cite{19}.) As a matter of fact, from this perspective, \eqref{e1.1}  is also called the {\it generalized porous media equation}.

It should be emphasized also that this equation describes the time evolution of the one-dimensional marginal law density of the probabilistically {weak} solution $X=X(t)$ to the \mkv\ stochastic differential equation
\begin{equation}\label{e1.2}
\hspace*{-4mm}\barr{l}
dX(t)=D(X(t))b\(\!\dd\frac{d\call_{X(t)}}{dx}(X(t))\!\)\!dt
{+}\(\dd\frac{2\beta\(\frac{d\call_{X(t)}}{dx}(X(t))\)}
{\frac{d\call_{X(t)}}{dx}(X(t))}\)^{\!\!\!\frac12}dW(t),\vsp 
X(0)=X_0,\earr\hspace*{-2mm}\end{equation} 
where $\call_{X(t)}=u(t,x)dx$ is the law of $X(t)$ and $W(t)$ is an $(\calf_t)_{t\ge0}$ Brownian motion on a probability  space $(\ooo,\calf,\PP)$ with normal filtration $(\calf_t)_{t\ge0}$ (see \cite{3} and \cite[p.~197]{9}). As a matter of fact, under hypotheses which are in effect {in this paper}, SDE \eqref{e1.2} has a unique probabilistically weak solution~$X$ whose path laws form a nonlinear Markov process in the sense of McKean (see \cite{24a},~\cite{25a})  for details. From the results of this paper described below it will follow that it also has a unique stationary probabilistically weak solution with stationary measure having a bounded Lebesgue density (see Section \ref{s5.3} below).

The trends to equilibrium is a general feature of diffusion processes in statistical Physics and is present, as well, for solutions to \nfpes\ of the form \eqref{e1.1}. In the special case, where the  potential drift $D$ is of the form $D=-\nabla\Phi$, this can be formally proved by taking into account that for the free energy   $V:L^2(\rrd)\to\rr$ of the system, 
\begin{equation}\label{e1.3}
\barr{lcl}
V(u)&=&\dd\int_\rrd(\eta(u(x))+\Phi(x)u(x))dx,\vsp
\eta(r)&=&-\dd\int^r_0 d\tau\int^1_\tau\frac{\beta'(s)}{sb(s)}ds,\ r\ge0,\earr
\end{equation}
constituted by the generalized Boltzman--Gibbs entropy    $\eta$ and a function of energy type, is a Lyapunov function for equation \eqref{e1.1}, that is, we have
$$\frac d{dt}\,V(u(t))\le0,\ \ff t\ge0,\ V(u(t))\to V(u_\9)\mbox{ as $t\to\9$,}$$ 
where $u_\9$ is a stationary solution to equation \eqref{e1.1}. This is just the $H$-theo\-rem for the \fpe\ \eqref{e1.1} which, roughly speeking,  amounts to saying that the system evolves from an arbitrary far of equilibrium state $u_0$ toward a stationary state. In the special case of a linear diffusion equation, this stationary solution $u_\9$ is just the classical Gibbs distribution $\(\int_\rrd e^{-\Phi(x)}dx\)\1 e^{-\Phi(x)}dx$. The extension of the $H$-theorem to \nfpes\ of the form \eqref{e1.1} relies on a generalization of the classical Boltzmann--Gibbs  entropy to nonlinear diffusion processes, surfaced in se\-ve\-ral works including \cite{16}, \cite{17}, \cite{18}. In \cite{6} (see, also, \cite[Chap.~IV]{9}) we proved rigorously such a  result in the special case where $D=-\nabla\Phi$, $\beta$ is strictly monotonically increasing~and
\begin{eqnarray}
	&\barr{c}
	\Phi\in C^2(\rrd)\cap W^{1,2}\loc(\rrd),\ \Phi\ge1,\\[2mm]
	\dd\lim_{|x|\to\9}\Phi(x)=\9,\ %\vsp
	\Phi\1\in L^m\mbox{ for some }m\ge2.\earr\label{e1.4} \\[4mm]
	&\barr{c}
	\gamma_1\Delta\Phi(x)-b_0|\nabla\Phi(x)|^2\le0,\ \mbox{ a.e. }x\in\rrd,\label{e1.5}\\[2mm]
	\gamma_1=\sup\limits_{r\ge0}\beta'(r),\ b_0=\inf\limits_{r\ge0}b(r).\earr
	\end{eqnarray}
   If $\beta$ is not strictly monotone, then one can still prove that, under appropriate assumptions, the trajectory $\gamma(u_0)$ of $\{S(t)u_0;\,t\ge0\}$ is compact in $L^1(\rrd)$, the $\oo$-limit set of $\gamma(u_0)$ is nonempty and is invariant for $S(t)$.This  captures most of the asymptotic behaviour of the process (see \cite{5}, \cite{7} and  \cite{9}). 

Here, we extend this asymptotic result (the $H$-theorem) to a large class of drift terms $D$ which are not necessarily of gradient type, that is,  of the form $D=-\nabla\Phi+D_1$, where  $D_1$ is a divergence free vector which describes the {\it curl forces} field (see \cite{17g}, \cite{22}). 
Usually, the $H$-theorem for the \nfpe\ as well as for other nonlinear diffusion systems is proved by using an appropriate   Lyapunov function provided by the gene\-ra\-lized Boltzmann--Gibbs entropy. Herein, we shall use a different method based on the compactness  of the trajectory $\gamma(u_0)=\{S(t)u_0\}_{t\ge0}$ in $L^1(\rrd)$ combined with the regularity of the function $t\to S(t)u_0$ in the Sobolev space $H\1(\rrd)$. As a consequence, one proves (see Theorem \ref{t4.1}) that, if $\divv\,D\ge0$, and $D$ is bounded and strongly dissipative outside the origin, then for  $u_0\in L^\9$ and in a certain class of probability densities, which are rapidly decreasing to zero at infinity, there exists $u_\9=\lim\limits_{t\to\9}S(t)u_0$ strongly in $L^1(\rrd)$. Moreover,  $u_\9$ is a probability density and a  
stationary solution to the NFPE \eqref{e1.1}, that~is,
\begin{equation}\label{e1.6}
-\Delta\beta(u_\9)+\divv(Db(u_\9)u_\9)=0\mbox{ in }\cald'(\rrd).
\end{equation}
The difficulty is that, in order to get a solution $u$ to \eqref{e1.1} in $L^1(\rrd)$, we need to consider bounded $D$ and $b$. On the other hand, if $D,b$ are too small, then \eqref{e1.1} in general does not have a stationary solution which is a probability measure. So, our result identifies the appropriate balance conditions between the "strength" of the diffusion coefficient encoded in the derivative $\beta'$ of $\beta$ and the "strength" of the first order (i.e., the transport) part in order to have a stationary probability solution for \eqref{e1.1}.

%Another interesting property of the nonlinear \FP\ flow $t\to S(t)u_0$  derived herein 
%directly from its differentiability in $H\1$ norm is that, if $u_0$ is a probability density with finite entropy and finite moments of order 2, then it is absolutely continuous in the Wasserstein metric (Theorem \ref{t3.7}), and this has a physical interpretation in terms of the Monge--Kantorovich optimal transport problem~\cite{25}.  
%It should be mentioned, however, that if $D$ is not a gradient mapping, then \eqref{e1.1} is not a gradient flow type equation as this is defined in \cite{1stea}, \cite{1a} or \cite{25}.

\bk\n{\bf Notations.} $L^p(\rr^d),\ 1\le p\le\9$ (denoted $L^p$) is the space of all Lebesgue measurable and $p$-integrable functions on $\rr^d$, with the standard norm $|\cdot|_p$. $(\cdot,\cdot)_2$ denotes the inner product in $L^2$. By $L^p_{\rm loc}$ we denote the corres\-pon\-ding local space. Let $C^k(\rr)$ denote the space of continuously differentiable functions up to order $k$ and $C_b(\rr)$ the space of continuous and bounded functions on $\rr$, respectively. For any open set $\calo\subset\rr^d$, let $W^{k,p}(\calo)$, $k\ge1$, denote  the standard Sobolev space  on $\calo$ and by $W^{k,p}_{\rm loc}(\calo)$ the correspon\-ding local space.\break We set $W^{1,2}(\calo)=H^1(\calo)$, $W^{2,2}(\calo)=H^2(\calo)$,   $H^1_0(\calo)=\{u\in H^1(\calo),$ $u=0$ on $\pp\calo\}$ where $\pp\calo$ is the boundary of $\calo$. By $H^{-1}(\calo)$ we denote the dual space of $H^1_0(\calo)$ (of $H^1(\rr^d)$, respectively, if $\calo=\rr^d$). We shall also set $H^k=H^k(\rrd)$, $k=1,2,$ and $H\1=H\1(\rrd)$ endowed with the Hilbertian scalar product $(u,v)_{-1}=((I-\Delta)\1u,v)_2$, $\ff u,v\in H\1$, where $(I-\Delta):H^1\to H\1$, and its restriction $(I-\Delta):L^2\to L^2$ is the operator $u\to u-\Delta u$ with the domain $H^2$. For each $k\ge1$, $C^k(\calo)$ is the space of continuously differentiable functions up to oder $k$, and by $C^k_b(\calo)$ the space $\{u\in C^k(\calo);D^\alpha u\in L^\9(\calo);|\alpha|\le k\}$, where $D^\alpha=D^{\alpha_1}_1...D^{\alpha_m}_m,$ $|\alpha|=\alpha_1+\alpha_2+\cdots+\alpha_m$, $D_i=\frac\pp{\pp x_i},$ $i=1,...,d$. 
$C^\9_0(\calo)$ is the space of infinitely dif\-fe\-ren\-tiable real-valued functions with compact support in $\calo$ and $\cald'(\calo)$ is the dual of $C^\9_0(\calo)$, that is, the space of Schwartz distributions on $\calo$. 
%${\rm Lip}(\rr)$ is the space of real-valued Lipschitz functions on $\rr$ with the norm denoted by $|\cdot|_{\rm Lip}$. 
$C([0,\9);L^1(\rr^d))$ is the space of continuous functions $y:[0,\9)\to L^1(\rr^d)$. Let  $C^\9_0([0,\9)\times\rr^d)$ denote the space of all $\vf\in C^\9([0,\9)\times\rr^d)$ such that $support\,\vf\subset K$, where $K$ is compact in $[0,\9)\times\rr^d$. 

We shall also use the following notations:
$$\barr{c}
\beta'(r)\equiv\dd\frac d{dr}\,\beta(r),\ b'(r)\equiv\frac d{dr}\,b(r), %\beta_r(r)=\frac\pp{\pp r}\,\beta(r),
\earr$$
$$\barr{c}
y_t=\dd\frac\pp{\pp t}\,y,\ \Delta y=\dd\sum^d_{i=1}\frac{\pp^2}{\pp x^2_i}\,y,\ \nabla y=\left\{\frac{\pp y}{\pp x_i}\right\}^d_{i=1},\earr$$
$$\barr{c}
 {\rm div}\,y=\dd\sum^d_{i=1}\frac{\pp y_i}{\pp x_i},\ y=\{y_i\}^d_{i=1}.\earr$$  
%For $0<\alpha<1$ and $\calo\subset\rrd$, we denote by $C_{0,\alpha}(\ov\calo)$ the space of $\alpha$-H\"older continuous functions on $\ov\calo$. We also set $$C_{\ell,\alpha}(\ov\calo)=\{u\in C^\ell(\ov\calo);\ D^ku\in C_{0,\alpha}(\ov\calo),\ k=1,...,\ell\}.$$ 

In the following, we shall denote the Euclidean norm in all spaces $\rr^d$, $d\ge2$, by~the same symbol $|\cdot|$. By $\oo_d$ we denote the volume  of the unit ball in $\rrd$. % and by $\Gamma$ the classical gamma function.

By $\calp=\calp(\rr^d)$ we denote the set of all probability densities $u$ on $\rr^d$, that~is,
\begin{equation}\label{e1.7}
	\calp=\left\{\rho\in L^1(\rr^d);\ \rho\ge0,\mbox{ a.e. in }\rr^d,\int_{\rr^d}\rho(x)dx=1\right\}.\end{equation}
%We also set
%\begin{equation}\label{e1.7a}
%\calp_2=\{\rho\in\calp;\ \int_\rrd\rho(x)|x|^2dx<\9\}.
%\end{equation}	
%Given two functions $\rho_1,\rho_2\in\calp_2$, the Wasserstein distance of order 2 between $\rho_1$ and $\rho_2$ is defined by (see, e.g., \cite{25}, p.~93)
%\begin{equation}\label{e1.7aa}W_2(\rho_1,\rho_2)=\left(\inf_{\lbb\in\Pi(\rho_1,\rho_2)}\int_{\rrd\times\rrd}|x-y|^2 d\lbb(x,y)\right)^{\frac12}.\end{equation}	Here, $\Pi(\rho_1,\rho_2)$ is the set of all measures $\lbb$ on $\rrd\times\rrd$ such that $\lbb$ admits $\mu=\rho_1\,dx$ and $\nu=\rho_2\,dx$ as {\it marginals} on $\rrd$, that is, $\lbb(B\times\rrd)=\mu(B)$ and $\lbb(\rrd\times B)=\nu(B)$ for all Borel sets $B\subset\rrd$. The Wasserstein space $\mathbb{W}_2(\rrd)$ is the set $\calp_2$ endowed with the Wasserstein distance $W_2$. 
	 %The definition extends to the set $\calp_p$ of all probability measures $\mu$ on $\rrd$ with finite moment of order $p\ge1$. 
	%The distance $W_2$ is a concept derived from the optimal transport theory (see \cite{25}) and, %is different from the standartd $L^2(\rrd)$ metric. 
%	roughly speaking, it is a measure of the 'distance' between two amounts of masses $\rho_1dx,\rho_2dx$ distributed in $\rrd$ (see \cite{19a} for examples). 
	
%	The convergence of a sequence $\{\rho_n\}$ in $\mathbb{W}_2(\rrd)$ is equivalent with the weak (narrow) convergence of $\{\rho_n\}$ plus the convergence of second order moments. 
	
Given a Banach space $H$, we denote by $L^p(0,T;H),\ 0<T\le\9$, the space of Bochner measurable $p$-integrable functions $u:(0,T)\to H$. By $C([0,T];H)$ we denote the space of $H$-valued continuous functions $u:[0,T]\to H$. By $W^{1,p}([0,T];H)$ we denote the Sobolev space
$$\left\{u\in L^p(0,T;H);\frac{du}{dt}\in L^p(0,T;H)\right\},$$
where $\frac{du}{dt}$ is the $H$-valued distributional derivative of $u$ (see, e.g., \cite[p.~23]{2}). We recall that each $u\in W^{1,p}([0,T];H)$ is absolutely continuous on $[0,T]$ and $\frac{du}{dt}(t)$ exists, a.e. on $(0,T)$. By $\cald'(0,T;H\1)$ we denote the space of $H\1$-valued distributions on $(0,T).$ %By $\calm_b$ we denote the space of bounded-Radon measures on $\rrd$. 
For each $0<T\le\9$, $L^p((0,T)\times\rrd)$ is the standard space of Lebesgue $p$-integrable real valued functions on $(0,T)\times\rrd.$ 
%The scalar product of $L^2$ is denoted by $(\cdot,\cdot)_2$.
We shall denote by $M^p$, $p\in(1,\9)$, the Marcinkiewicz space of all real valued measurable functions $y$ on $\rrd$ such that
\begin{equation}\label{e1.8}
	\barr{ll}
	\|y\|_{M^p}=\min\Big\{\!\!\!\!\!\!&\lbb\in[0,\9);\int_K|y(x)|dx\le\lbb({\rm meas}\,K)^{\frac1{p'}},\\
	&\mbox{ for all compact sets $K\subset\rrd$}\Big\}<
	\9;\ \dd\frac1{p'}=1-\frac1p.\earr
	\end{equation}
We note that (see \cite[Ch. V 3]{21})  
\begin{equation}\label{e1.9}
	M^p\subset L^q\loc\mbox{ for }q\in[1,p).
	\end{equation}
 Let $\calv$ be a real Banach space with the norm $\|\cdot\|$ and the dual $\calv^*$. A subset $A$ of $\calv\times \calv$ (equivalently, an operator from $\calv$ to itself) is called {\it accretive} if, for all $[x_1,y_1], [x_2,y_2]\in A$,
	\begin{equation}\label{e1.8a}	
		{}_{\calv}(y_1-y_2,w)_{\calv^*}\ge0,\  \mbox{ for some }  w\in J(x_1-x_2),
	\end{equation}
	where $J:\calv\to\calv^*$ is the duality mapping of the space $\calv$, that is, $J(x)=\{w\in\calv^*;\ {}_{\calv}(x,w)_{\calv^*}=
\|x\|^2\}$ and ${}_{\calv}(\cdot,\cdot)_{\calv^*}$ is the duality pairing on the space $\calv\times\calv^*$.  

 The accretivity of $A$ can be, equivalently, expressed as
\begin{equation}\label{e1.9a}
	\|x_1-x_2\|\le\|x_1-x_2+\lbb(y_1-y_2)\|,\ \   [x_i,y_i]\in A,\ i=1,2,\end{equation}
for some $\lbb>0$. 

 An accretive operator $A:\calv\to\calv$ is said to be $m$-{\it accretive}  \index{$m$-accretive operator} if \mbox{$R(I{+}\lbb A)=\calv$}  for some $\lbb>0$ (equivalently, for all $\lbb>0$). 
We denote by $D(A)=\{x\in \calv;$ $Ax\ne\emptyset\}$ the domain of $A$ and by $R(A)=\{y\in Ax;$ $ [x,y]\in A\}$ the range of~$A$. The operator $A$ is said to be {\it quasi-accretive} ({\it quasi-$m$-accretive}), if $A+\oo I$ is accretive ($m$-accretive, respectively) for some $\oo\in\rr.$

 Denote by $\ov{D(A)}$ the closure of $D(A)$ in $\calv$ and  consider the Cauchy pro\-blem  
\begin{equation}\label{e1.10}
	\left\{\barr{l}
	\dd\frac{dy}{dt}\ (t)+Ay(t)\ni0,\ \  t\in(0,\9),\sk\\
	y(0)=y_0.\earr\right.\end{equation}
	The function $y:[0,\9)\to \calv$ is said to be a {\it mild solution} to the Cauchy problem \eqref{e1.10} if $y\in C([0,\9);\calv)$ and, for each $T>0$, 
	
	$$y(t)=\lim_{h\to0}y_h(t)\mbox{ uniformly on }[0,T],$$
	where $y_h:[0,T]\to\calv$ is the step function
	\begin{equation}\label{e1.11}
		\barr{l}
		y_h(t)=y^j_h,\ \ff t\in[jh,(j+1)h),\ j=0,1,...,N=\mbox{$\left[\frac Th\right]$},\sk\\
		y^{j+1}_h+hAy^{j+1}_h\ni y^j_h,\ j=0,1,...,N_h,\sk\\
		y^0_h=y_0.\earr\end{equation}
We have (see, e.g., \cite[p.~130]{1}, \cite[p.~67]{2}) 

\begin{theorem}\label{t1.1}	
 Let $A:\calv\to \calv$ be a quasi-accretive operator such that
	\begin{equation}\label{e1.12}
		R(I+\lbb A)\supset \ov{D(A)}=K,\ \ff\lbb>0,\end{equation} 
		where $K$ is a closed convex set of $\calv$. 
	Then, for each $y_0\in\ov{D(A)}$, the Cauchy problem \eqref{e1.10} has a unique mild solution $y$. Moreover, $y$ is given by the exponential formula\vspace*{-2mm}
	\begin{equation}\label{e1.13}	
		y(t)=\lim_{n\to\9}\(I+\frac tn\ A\)^{-n}y_0\mbox{\ \ in }\calv,\end{equation}
	uniformly in $t$ on compact intervals. If $\calv$ is reflexive, then $y\in W^{1,\9}([0,T];\calv)$, $\ff T>0$. Moreover, if $\calv$ is uniformly convex along with its dual $\calv^*$, then $t\to y(t)$ is everywhere differentiable from the right and 
	$$\left\|\frac{d^+}{dt}\,u(t)\right\|\le e^{\oo t}\|A^0y_0\|,\ \ff t>0,$$
	where $A^0$ is the minimal section of $A$. 
\end{theorem}

The mapping $S(t):\ov{D(A)}\to\ov{D(A)}$ defined by $S(t)y_0=y(t)$ is a con\-ti\-nuous semigroup of quasi-contractions, that is,
\begin{equation}\label{e1.14}
	\barr{rcl}
	S(t+s)u_0&=&S(t)S(s)u_0,\ \ff t,s\ge0,\vsp
	\dd\lim_{t\to0}S(t)u_0&=&u_0,\vsp
	\|S(t)u_0-S(t)\bar u_0\|&\le&e^{\oo t}\|u_0-\bar u_0\|,\ \ff t\ge0,\ u_0,\bar u_0\in\ov{D(A)}.\earr
\end{equation}
The operator $A$ is called the {\it generator} of $S(t)$.

\section{The \FP\ flow in $L^1(\rrd)$}\label{s2}
\setcounter{equation}{0}

We shall briefly recall here the main existence theory for NFP equation \eqref{e1.1} in the space $L^1(\rrd)$ as developed in \cite{3}, \cite{4}, \cite{8}, \cite{9}. We shall assume  the following hypotheses: 
\begin{itemize}
\item[(i)] {\it $\beta\in C^2(\rr),\ \beta(0)=0$ and, for some $\alpha^*_1>0,$ 
\begin{eqnarray}
&0<\beta'(r)\le\alpha^*_1,\ \ff r\in\rr\setminus\{0\}. \label{e2.1}
\end{eqnarray}}
\item[(ii)] {\it $D\in L^\9(\rrd;\rrd),\ \divv\,D\in L^m\loc(\rrd),\ (\divv\,D)^-\in L^\9$, where $m>\frac d2$.}
	% if $d\ge2$ and $m=1$ if $d=1$.}
\item[(iii)] {\it $b\in C^1(\rr),\ b\in C_b(\rr),\ %b\in  C_b(\rr),\
	 b(r)\ge0,\ \ff r\in\rr$ and, for some $\alpha_2>0$,
\begin{equation}\label{e2.2}
|b'(r)r+b(r)|\le\alpha_2\,\beta'(r),\ \ff r\in\rr.\end{equation}}\end{itemize}
\n We note that
%,  for $b\in C^1(\rrd)$,
 \eqref{e2.2} is equivalent to
\begin{equation}\label{e2.2a}
|b(r)r-b(\bar r)\bar r|\le\alpha_2|\beta(r)-\beta(\bar r)|,\ \ff  r,\bar r\in\rr.\end{equation}
%and that $b\in C^1(\rr),$ \eqref{e2.1} and \eqref{e2.2} imply that $b'\in C_b(\rr)$. 
We also note that, if $\beta'>0$ on $\rr$, then \eqref{e2.2} always holds for all $r$ in a compact subset $K$ of $\rr$ with $\alpha_2$ depending on $K$.
%\item[(iv)] {\it $\beta(r)\ge\alpha_3|r|^m,\ \ff r\ge0,$ where $m\ge1$.}

In the following, we shall also use the notation
$$b^*(r)=b(r)r,\ \ff r\in\rr.$$
\begin{definition}\label{d2.1}\rm A function $ u :[0,\9)\to L^1$ is said to be a {\it mild solution} to the \nfpe\ \eqref{e1.1} if $ u \in C([0,\9);L^1)$ and we have	
	\begin{equation}\label{e2.3}
		u (t)=\dd\lim_{h\to0} u_h(t)\mbox{ in }L^1,\ \ff\,t\in[0,\9), 
	\end{equation}uniformly on compacts in $[0,\9)$, 
	where, for each $T>0$,  $ u_h:[0,T]\to L^1$ is the step function,
	\begin{eqnarray}
		& u_h(t)= u ^j_h,\ \ff\,t\in [jh,(j+1)h),\ j=0,1,...,N_h=\mbox{$\left[\frac Th\right]$},\label{e2.4}\\[1mm]  
		& u ^{j+1}_h-h\Delta\beta(u ^{j+1}_h)+h\ {\rm div}(Db( u ^{j+1}_h) u ^{j+1}_h)= u ^{j}_h\mbox{ in }\cald'(\rrd),\label{e2.5}\\[1mm] 
		& u ^j_h\in L^1,\ \ff\,j=0,...,N;\  u ^0_h= u_0.\label{e2.6} 
	\end{eqnarray}
\end{definition}
If we denote by $A:L^1\to L^1$ the operator
\begin{equation}\label{e2.7} 
	\barr{rcl}
	A(u)&=&-\Delta\beta(u)+{\rm div}(Db(u)u),\ \ff\,u\in D(A),\vspace*{2,5mm}\\
	D(A)&=&\left\{u\in L^1;-\Delta\beta(u)+{\rm div}(Db(u)u)\in L^1\right\},\earr\end{equation}
	\newpage 
\n where $\Delta$ and div are taken in the sense of Schwartz distributions on $\rrd$, then  the system \eqref{e2.4}--\eqref{e2.6} can be written as
\begin{equation}\label{e2.9}
	\barr{l}
	u ^{j+1}_h+hA( u ^{j+1}_h)= u ^j_h,\ j=0,1,...,N,\vsp
	u ^0_h= u_0.\earr\end{equation}
As seen earlier in \eqref{e1.11}, this means   that $u$ is a {\it mild solution} \index{mild solution} to the Cauchy problem \index{Cauchy problem}
\begin{equation}\label{e2.10} 
	\barr{l}
	\dd\frac{d u }{dt}+A( u )=0,\ \ff\,t\ge0,\sk\\
	u (0)= u_0.\earr\end{equation}
By Theorem \ref{t1.1}, the Cauchy problem \eqref{e2.10} has a unique mild solution $u$ for each $u_0\in\ov{D(A)}$ if $A$ is quasi-accretive and $\ov{D(A)}\subset R(I+\lbb A)$, $\ff\lbb>0$. In particular, this happens if $A$ is $m$-accretive in $L^1$ and this is indeed the case for the  operator $A$. 
In fact, we have 
%(see~\cite[Lemma 3.1]{4} or Proposition~2.3 in \cite{9}, p.~69),

\begin{proposition}\label{p2.1} Under Hypotheses {\rm(i)--{(iii)}}, the operator $A$ defined by \eqref{e2.7} is $m$-accretive in $L^1$ and $\ov{D(A)}=L^1$. Moreover, one has $(I+\lbb A)\1u\ge0$, if $u\in L^1$, $u\ge0$, and 
\begin{eqnarray}
	&(I+\lbb A)\1(\calp)\subset\calp,\ \ff \lbb>0,\label{e2.11}\\[1mm]
	&\barr{r}|(I+\lbb A)\1f|_\9\le(1+\lbb|(\divv\,D)^-|_\9|b|_\9)|f|_\9,\vsp
	 \ff f\in L^1\cap L^\9,\ \lbb>0.\earr\label{e2.12}
\end{eqnarray}
If ${\rm div}\,D\ge0$, a.e. on $\rrd$, then
\begin{equation}
\label{e2.12a}
|(I+\lbb A)\1f|_\9\le|f|_\9,\ \ff\lbb>0.
\end{equation}
\end{proposition}

\begin{remark}\label{r2.3} \rm Instead of \eqref{e2.12}, a weaker estimate was proved in \cite[Lemma 3.1]{4} or in  in \cite[Proposition~2.3, p.~69]{9}. But the proof of the inequality (2.8) in Lemma 2.2 from \cite{12z} immediately goes over to the case here.
	\end{remark} 

By Proposition \ref{p2.1}, we get

\begin{theorem}\label{t2.2} Under Hypotheses {\rm(i)--{(iii)}}, for each $u_0\in L^1$ there is a unique mild solution $u$ to the Cauchy  problem \eqref{e2.10} $($equivalently to NFPE \eqref{e1.1}$)$. Moreover, if $u_0\ge0$, then $u(t)\ge0$ on $\rrd$, and if $u_0\in\calp$, then
		\begin{equation}\label{e2.13}
		u(t)\in\calp,\ \ff t>0,
		\end{equation}
	and
\begin{equation}\label{e2.14}
	u(t)\in L^\9,\ \ff t\ge0,\mbox{ if }u_0\in L^\9\cap L^1.
\end{equation}	
If ${\rm div}\,D\ge0$, a.e. on $\rrd$, then
\begin{equation}
\label{e2.14a}
|u(t)|_\9\le|u_0|_\9,\ \ff t\ge0. 
\end{equation}
	The mapping $S(t)u_0=u(t,\cdot)$ is a continuous semigroup of contractions in the space $L^1$.
	\end{theorem}

\n By \eqref{e2.13} the semigroup $S(t)$ leaves invariant the set $\calp$ of all probability den\-si\-ties on $\rrd$ (see \eqref{e1.7}) and, by \eqref{e2.14},  $	S(t)u_0\in L^\9,\ \ff t\ge0$, if $u_0\in L^1\cap L^\9$.   
 Moreover, if $\divv\,D\ge0,$ a.e. on $\rrd$, it follows by \eqref{e2.14a}   that
\begin{equation}\label{e2.15}
|S(t)u_0|_\9\le|u_0|_\9,\ \ff t\ge0,\ u_0\in L^1\cap L^\9.	
\end{equation}
For the initial data $u_0$ in the set
\begin{equation}
\label{e2.18}
K_M=\{u_0\in L^1\cap L^\9;\ 0\le u_0\le M,\mbox{ a.e. on }\rrd\},
\end{equation}
where $M>0$, the hypotheses of Theorem \ref{t2.2} can be modified as follows
\begin{itemize}
	\item[(k)] $\beta\in C^2([0,\9)),\ \beta(0)=0,\ \beta'(r)>0,\ \ff r\ge0.$
	\item[(kk)] $D\in L^\9(\rrd;\rrd),\ \divv\,D\in L^m\loc(\rrd)$ for $m>\frac d2$. % if $d\ge2$ and $m=1$ if $d=1$;
	\begin{equation}
	\label{e2.19}
	\divv\,D\ge0,\mbox{ a.e. on }\rrd.
	\end{equation}
	\item[(kkk)] $b\in C^1([0,\9)),\ b(r)>0,\ \ff r\ge0$. 
\end{itemize}  
In particular, Hypothesis (k) is satisfied for functions $\beta$ of the form
$$\beta(r)=r\eta_1(r)+\eta_2(r),\ \ff r\ge0,$$
where $\eta_i\in C^2([0,\9)),\ \eta'_i(r)\ge0,\ \ff r\ge0,\ i=1,2,\ \eta'_1(0)>0.$ 

\begin{theorem}
	\label{t2.5} Let $M$ be  arbitrary, but fixed. Then, under Hypotheses {\rm(k)--(kkk)}, for each $u_0\in K_M$ there is a unique mild solution $u$ to the Cauchy pro\-blem \eqref{e2.10}. Moreover, we have
	\begin{equation}
	\label{e2.20}
	u(t)\in K_M,\ \ff t\ge0,
	\end{equation}	
	and, if $u_0\in K_M\cap\calp$, then $u(t)\in K_M\cap\calp$, $\ff t>0$. The mapping $u_0\in S(t)u_0=u(t)$ is a continuous semigroup of contractions in $L^1$.
\end{theorem}

\begin{proof} By Theorem \ref{t1.1} and \eqref{e1.9a}, it suffices to show that the operator $\wt A:L^1\!\to\! L^1$,  defined by \eqref{e2.7} and with the domain $$D(\wt A)=\{u\in K_M;-\Delta\beta(u)+\divv(Db(u)u)\in L^1\}=D(A)\cap K_M,$$ satisfies
	\begin{eqnarray}
	&\ov{D(\wt A)}\subset (I+\lbb\wt A)(D(\wt A)),\ \ff\lbb>0,\label{e2.21}\\[1mm]
	&|u_1-u_2|\le|u_1-u_2+\lbb(\wt Au_1-\wt Au_2)|_1,\ \ff\lbb>0,\ \ff u_1,u_2\in D(\wt A).\qquad \label{e2.22}
	\end{eqnarray}	
	The latter follow by Proposition \ref{p2.1} applied to the operator 
	$$\barr{rcl}
	A_M(u)&=&-\Delta\beta_M(u)+\divv(Db_M(u)u),\vsp
	D(A_M)&=&\{u\in L^1; -\Delta\beta_M(u)+\divv(Db_M(u)u)\in L^1\},\earr$$
	where $\beta_M$ and $b_M$ are the point resp. axial symmetric extensions of 
	\begin{equation}
	\label{e2.23}
	\barr{c}
	\beta_M(r)=\beta(r),\ \ff r\in[0,M];\vsp
	\beta_M(r)=\beta(M)+\dd\int^r_M\beta'(\tau)e^{-(\beta'(\tau)-\beta'(M))^2}d\tau,\ \ff |r|>M;\vsp 
	b_M(r)=b(r),\, \ff r\in[0,M];
	\, b_M(r)=b(M){+}(r{-}M)b'(M),\, \ff r>M.\earr
	\end{equation}
	For \eqref{e2.22} this is immediate,  and, since $\beta_M$ and $b_M$ satisfy Hypotheses (i)--(iii) and $\divv\,D\ge0$, it follows by \eqref{e2.12} that, for each $f\in K_M$ and $\lbb>0$, there is a unique solution $u_M\in D(\wt  A)$ to
	$$u_M-\lbb\Delta\beta(u_M)+\lbb\,\divv(Db_M(u_M)u_M)=f\mbox{\ \ in }\cald'(\rrd),$$
	and the mapping $f\to u_M$ is a contraction in $L^1$ and in $L^\9$. Hence, since clearly $\ov{D(\wt A)}=K_M$, %the $L^1$-closure of $D(\wt A)$ is contained in $K_M$,
	 \eqref{e2.20}--\eqref{e2.21} hold. %Furthermore, clearly, $\ov{D(\wt A)}=K_M$. 
	%Moreover, as seen in Proposition \ref{p2.1}, $u_M\in K_M$ and so, by \eqref{e2.23} it follows that $(I+\lbb \wt A)\1f=(I+\lbb A_M)\1f$ and, therefore, \eqref{e2.21}--\eqref{e2.22} hold, as claimed.
\end{proof}

As mentioned earlier, we shall refer in the following to the semigroup \mbox{$S(t):L^1\to L^1$} as the {\it \nfp\ flow in $L^1$}. We refer to the work \cite{9} for further properties and the existence of this semigroup under more general assumptions on the coefficients of NFPE \eqref{e1.1}. It should be mentioned also that, under Hypotheses (i)--{(iii)} as well as under (k)--(kkk), $u=S(t)u_0$ is the unique distributional solution in $L^\9$ to NFPE \eqref{e1.1}, which is narrowly continuous in $t$. This result establishd in \cite{8} is essential to identify $u(t)=S(t)u_0$ with the probability law of the solution to the  McKean--Vlasov SDE \eqref{e1.2}, where $\call_{X_0}=u_0\,dx$. (See~\cite{9}.) Though $L^1(\rrd)$ is the natural functional space for the  treatment of NFPE \eqref{e1.1} as an infinite dimensional Cauchy problem, a major drawback of the  $L^1$ approach is represented by the fact that the semigroup $S(t)$ given by Theorem \ref{t2.2} is not differentiable in $t$ on $(0,\9)$. This is a serious disadvantage for a ri\-go\-rous treatment of the asymptotic behaviour of the \nfp\ flow, which in the absence of time regularity of $S(t)$ remains at a formal level only. This is overcome in this  paper by showing that the semigroup $S(t)$ is differentiable in the Sobolev space $H\1(\rrd)$.  For the sake of simplicity and having in mind the future  requirements, we shall do this under Hypotheses (k)--(kkk) of Theorem \ref{t2.5}.

\section{The nonlinear \FP\ flow  in~$H\1(\rrd)$}\label{s3}
\setcounter{equation}{0}

Let $M>0$ be arbitrary but fixed and let $S(t):K_M\to K_M$ be the continuous semigroup defined by Theorem \ref{t2.5}. We set
\begin{equation*}\label{e3.1}
%\calk=\{u_0\in L^1;\,j(u_0)\in L^1\},\ \
g(r)=\int^r_0\beta(s)ds, \ r\ge0.\end{equation*}
%It is easily seen that $\calk\subset L^2$ and that it is dense in $H\1$.

\begin{theorem}\label{t3.1} Let $u_0\in K_M$. Then, under hypotheses {\rm(k)--(kkk)}, the function  $t\to S(t)u_0$ is absolutely continuous and  a.e. differentiable in $H\1$ on $(0,\9)$, and
	\begin{eqnarray}
	&\dd\frac d{dt}S(t)u_0-\Delta\beta(S(t)u_0)+\divv(Db(S(t)u_0)S(t)u_0)=0.\mbox{ a.e. }t>0,\label{e3.2}\\[2mm]
	&\beta(S(t)u_0)\in L^2(0,T;H^1),\,g(S(\cdot)u_0)\in L^\9(0,T;L^1),\ \ff T>0,\label{e3.3}\\[2mm]
	&\barr{r}
	\dd\int_\rrd g(S(t)u_0)(x)dx+\int^T_0\int_\rrd|\nabla\beta(S(t)u_0)(x)|^2dx\,dt\vsp
	\le C_T|u_0|_1|u_0|_\9,\ 
  \ff t\in[0,T].\earr\label{e3.4}
	\end{eqnarray}
\end{theorem}

\begin{proof} We recall that, for each $T>0$, we have by \eqref{e2.3}--\eqref{e2.6} 
	\begin{equation}\label{e3.5}
	S(t)u_0=\lim_{h\to0}u_h(t)\mbox{ in }L^1,\ \ff t\in[0,T],\end{equation}
	and, by Proposition \ref{p2.1} and \eqref{e2.5}, it follows that $\beta(u^{j+1}_h)\in H^1$. Hence, applying $\raise-1mm\hbox{${}_{H^{1}}$}\!\!\<\beta(u^{j+1}_h),\cdot\>_{\!H^{-1}}$ to \eqref{e2.5} yields 
	
	\begin{equation}\label{e3.6}
	\barr{l}
	\dd\int_\rrd g(u^{j+1}_h)dx
	+h\int_\rrd|\nabla\beta(u^{j+1}_h)|^2dx\vsp
	\qquad\dd\le h\dd\int_\rrd Db^*(u^{j+1}_h)\cdot\nabla\beta(u^{j+1}_h)dx
	+\dd\int_\rrd g(u^{j}_h)dx\vsp
	\qquad\dd\le\frac h2\dd\int_\rrd|\nabla\beta(u^{j+1}_h)|^2dx+\frac h2|D|^2_\9|b|^2_\9|u^{j+1}_h|_1
	|u^{j+1}_h|_\9\vsp
	\qquad+\dd\int_\rrd g(u^{j}_h)dx,\  j=0,1,...,N_h=\left[\mbox{$\frac Th$}\right]. 
	\earr
	\end{equation}
	We also have
	\begin{equation}\label{e3.7}
	|u^{j+1}_h|_\9\le|u_0|_\9\le M,\ |u^{j+1}_h|_1\le|u_0|_1,\ j=0,1,...,N_h.\end{equation}
 	This yields
	$$\barr{r}
	\dd\int_\rrd g(u^{j+1}_h)dx+\frac h2\int_\rrd|\nabla\beta(u^{j+1}_h)|^2dx
	\le\dd\int_\rrd g(u^{j}_h)dx+\gamma h|u_0|_1|u_0|_\9,\\ j=0,1,...,N_h,\earr$$
	where $\gamma=\frac1{2}\,|D|^2_\9|b|^2_\9$. 
	 This yields
	\begin{equation}\label{e3.7aa}
	\barr{l}
	\dd\int_\rrd g(u^{j+1}_h)dx+\frac  h2\sum^{j+1}_{k=1}\int_\rrd|\nabla\beta(u^k_h)|^2dx\\
	\qquad\le\dd\int_\rrd g(u_0)dx
	+\gamma h|u_0|_1|u_0|_\9,\  j=0,1,...,N_h,\earr\end{equation}
	and, therefore,
	\begin{equation}\label{e3.9s}
	\barr{r}
	\dd\int_\rrd g(u_h(t,x))dx
	+\frac12\int^t_0\int_\rrd|\nabla\beta(u_h(s,x))|^2dx\,ds\vsp 
	\quad\le\dd\int_\rrd g(u_0)dx
	+\gamma T|u_0|_1|u_0|_\9,\ t\in(0,T),\earr\end{equation}
	and so, for some sequence $h_n\to0$, $\nabla\beta(u_{h_n})\to\nabla\beta(u)$ weakly in $L^2(0,T;L^2)$ and letting $h_n\to0$ in \eqref{e3.9s},  we get for $u(t,x)=(S(t)u_0)(x)$
	   the estimate  
	$$\barr{r}
	\dd\int_\rrd g(u(t,x))dx+\frac12\int^t_0\int_\rrd|\nabla\beta(u(s,x))|^2dx\,ds\vsp
	\qquad\dd\le\int_\rrd g(u_0)dx+\gamma T|u_0|_1|u_0|_\9,
	 t\in[0,T],\earr$$and \eqref{e3.4} follows.\newpage

	Now, coming back to \eqref{e2.3}--\eqref{e2.5}, we see that by \eqref{e2.6} 
	$$\barr{ll}
	-\dd\int^{T-h}_0\int_\rrd u_h(t,x)\,\frac{\vf(t+h,x)-\vf(t,x)}h\,dx\,dt\vsp
	\qquad
	-\dd\int^{T-h}_0\int_\rrd u_h(t,x)\Delta_x\vf(t,x)dx\,dt\vsp\qquad-\dd\int^{T-h}_0\int_\rrd Db(u_h(t,x))u_h(t,x)\cdot\nabla_x\vf(t,x)dx\,dt\vsp\qquad=\dd\int_\rrd\(\frac1h\int^0_{-h}\vf(t+h,x)dt\)u_0(x)dx,\ \ff\vf\in C^\9_0([0,T)\times\rrd),
	\earr$$
	and, for $h\to0$, we get
	$$\barr{ll}
	-\dd\int^T_0\int_\rrd u(t,x)\frac{\pp\vf}{\pp t}(t,x)dt\,dx-\int^T_0\int_\rrd u(t,x)\Delta_x\vf(t,x)dt\,dx\vsp
	\qquad-\dd\int^T_0\int_\rrd Db(u(t,x))u(t,x)\cdot\nabla_x\vf(t,x)dx
	-\dd\int_\rrd u_0(x)\vf(0,x)dx=0,\earr$$
	which means that $u$ satisfies \eqref{e3.2} in $\cald'((0,T)\times\rrd)$ and also that
	$$\frac{\pp u}{\pp t}\in L^2(0,T;H\1)\mbox{ in }\cald'(0,T;H\1).$$
	Hence, $t\to u(t)=S(t)u_0$ is $H\1$-absolutely continuous and a.e.differentiable on $[0,T]$ and \eqref{e3.2} holds, a.e. on $(0,\9)$, as claimed.\end{proof}

\section{The asymptotic behaviour\\ and the $H$-theorem}\label{s4}
\setcounter{equation}{0}
\setcounter{claim}{0}

In this section, we shall study the convergence in $L^1$ for $t\to\9$ of the solution $u(t)\equiv S(t)u_0$ to NFPE \eqref{e1.1}. 
We shall assume herein that, besides Hypotheses (k)--(kkk) in Section \ref{s2}, the following conditions hold  
\begin{equation}
\dd\lim_{N\to\9}\sup_{x\in B^c_N}\,\frac{D(x)\cdot x}{|x|}
	<-\alpha_0\ \mbox{ for some }\alpha_0\in(0,\9),\label{e4.2}
	\end{equation}
where $\alpha_0>0,$ $B^c_N=\{x\in\rrd;\ |x|\ge N\},\ N>0.$ 

For each $M>0$, we set
\begin{eqnarray}
\alpha^M_1&=&\dd	\inf\left\{\frac{b^*(r)}{\beta(r)};\ r\in[0,M]\right\},\label{e4.3}\\[1mm]
\alpha^M_2&=&\dd	\inf\left\{\frac{\beta(r)}r;\ r\in[0,M]\right\},\label{e5.3a}\\[1mm]
\alpha^M_3&=&
\sup\{\beta'(r);\ r\in[0,M]\},\label{e5.4b}%\\[1mm]
\end{eqnarray}
\begin{eqnarray}\alpha^M_4&=&\dd\sup\left\{
\frac{b'(r)r+b(r)}{\beta'(r)};\ r\in[0,M]\right\}\label{e5.5a}
%\\[1mm]
%{\rm div}\,D&\in&L^1\cap L^2.\label{e5.4a} 
 \end{eqnarray}
and note that, by (k)--(kkk), $\alpha^M_i>0$ for $i=1,2,3,4$, and $\alpha^M_1\le\alpha^M_4,$ $\alpha^M_2\le\alpha^M_3.$

For each $u_0\in K_M\cap\calp$ we shall denote by $\oo(u_0)$ the $\oo$-limit set of the trajectory $\{S(t)u_0,\ t\ge0\}$ in $L^1$, that is, 
$$\oo(u_0)=\left\{v=\lim\limits_{t_n\to\9}S(t_n)u_0\mbox{ in }L^1,\mbox{ for some sequence $t_n\to\9$}\right\}.$$
We know (see \cite{15} or \cite[p.~207]{9}) that, if $\oo(u_0)\ne\emptyset$, then, for each $t>0$,  $S(t)$ is a homeo\-morphism on $\oo(u_0)$.  

For each $M>0$ we set
$$\Sigma_M=\{u_0\in\calp\cap L^\9;|u_0|_\9\le M\}.$$
Theorem \ref{t4.1} is the main result of this work.

 \subsection{Convergence to equilibrium and the existence\\ of~stationary solutions}\label{s5.1}

\begin{theorem}\label{t4.1} Assume that $d\ge2$, Hypotheses {\rm(k)--(kkk)}  and \eqref{e4.2} hold.  
	Let $M>0$ and  $\alpha\in\left(0,\frac14\,\alpha_0\alpha_1^M\right]$ be such that, for $R:=\frac{d-1}\alpha$,
	$$D(x)\cdot x\le-\alpha_0|x|,\ \ff x\in B^c_R.$$
\begin{equation}\label{e5.7a}
M\alpha^M_3\oo_d\(\dd\frac{d-1}{\alpha}\)^d
d\(\frac{2d-1}{d\alpha}-
\frac1{\alpha^M_4|D|_\9}\)\le\alpha^M_2,
\end{equation}
with $\alpha^M_i,\ i=1,2,3,4$   as in \eqref{e4.3}--\eqref{e5.5a}, respectively. 

Let $u_0\in\Sigma_M$ be such that 
\begin{equation}\label{e4.4}
\int_\rrd u_0(x)\exp(\alpha|x|)dx<\9.\end{equation}
Then, $\oo(u_0)\ne\emptyset.$ Moreover, 
% {if $u_0\in\calk\cap\calp$, then} 
 $\oo(u_0)$ is single valued, that~is,
\begin{equation}\label{e4.4a}
\oo(u_0)=u_\9=\lim_{t\to\9}S(t)u_0\mbox{ in }L^1,\end{equation} 
and $u_\9\in\Sigma_M$ is a solution to the {\it stationary \fpe}
\begin{equation}\label{e4.5}
-\Delta\beta(u_\9)+\divv(Db(u_\9)u_\9)=0\mbox{ in }\cald'(\rrd).\end{equation}
\end{theorem}

\n We note that for any $M>0$, condition \eqref{e5.7a} holds for $\alpha_0\ge\alpha^M_0$   sufficiently\sk\ large. If $\alpha^M_i$, $i=1,2,3,4$, are independent of $M$, then $\alpha^M_0$ can be chosen independent of $M$.\bk

\n{\it Proof.} We shall prove the theorem in several steps, the first one being
	
\begin{lemma}\label{l4.2} The trajectory $\gamma(u_0)=\{S(t)u_0;\,t\ge0\}$ is compact in $L^1$.\end{lemma}

\begin{proof}   Let $\calm$ be the closed convex set of $L^1$ defined by
\begin{equation*}\label{e4.6}
\calm=\left\{f\in\Sigma_M;\int_{B^c_R} {f}(x)\vf(x)dx\le \int_{B^c_R}u_0(x)\vf(x)dx\right\},
\end{equation*}
where $\vf$ is given by \eqref{e6.2}, where $c$ and $c_0$ are as in Lemma \ref{l6.1},   for $\gamma=\frac{b^*(u)}{\beta(u)}$, $R=\frac{d-1}\alpha$. 
%$$N=\int_{B^c_R} u_0(x)\vf(x)dx.$$
Consider the restriction $\wt A$ of the operator $A$ to $D(A)\cap\calm,$ that is,
\begin{equation}\label{e4.7}
\wt Au=Au,\ \ff u\in D(\wt A)=D(A)\cap\calm.\end{equation}
(Here, $A$ is the generator of $S(t)$ defined by \eqref{e2.7}.
%\end{proof}

\begin{claim}\label{claim4.1} We have
\begin{equation}\label{e4.8}
(I+\lbb A)\1(\calm)\subset\calm,\ \ff\lbb>0,\ \lbb\in(0,\lbb_0),\end{equation}
for some $\lbb_0>0$ sufficiently small.
\end{claim}

\begin{proof} As seen earlier in Theorem \ref{t2.5}, we may assume that 
	%We shall first prove \eqref{e4.8} under the additional condition
\begin{equation}\label{e5.10a}
	\beta'(r)\ge\alpha^*_2>0,\ \ff r\ge0,\end{equation}
	which is necessary for the use of Lemma \ref{l6.2}. \newpage
	
	Let $f\in\calm$. 
Since, as seen earlier in Proposition \ref{p2.1}, $(I+\lbb A)\1(K_M\cap\calp)$ $\subset K_M\cap\calp$, while by \eqref{e2.12a}, $|(I+\lbb A)\1f|_\9\le|f|_\9,$ $\ff \lbb>0$, it suffices to prove that 
$$\int_{B^c_R}(I+\lbb A)\1(f)\vf\,dx\le \int_{B^c_R}f\vf\,dx,\ \lbb>0.$$
Equivalently,
\begin{equation}\label{e4.9}
\int_{B^c_R} u_f\vf\,dx\le \int_{B^c_R}f\vf\,dx,\ \lbb>0,\end{equation}
where $u_f\in D(A)$ is the solution to the equation
\begin{equation}\label{e5.12a}
	u_f-\lbb\Delta\beta(u_f)+\lbb\,\divv(Db^*(u_f))=f\mbox{ in }\cald'(\rrd),\end{equation}
given by Proposition \ref{p2.1} for $0<\lbb<\lbb_0$.   

%Arguing as in the proof of \eqref{e3.37aaaa}, 
We set $\eta_n(x)=\eta\(\frac{|x|^2}{n}\)$, where $\eta\in C^2([0,\9))$, $0\le\eta\le2$, $\eta(r)=1$, $\ff r\in[0,1]$; $\eta(r)=0$, $\ff r\ge2$, $|\eta'(r)|\le2$. 

Let $\vf_n=\eta_n\vf,\ n\in\nn$ and
$$\barr{c}
(u_f)_\vp=u_f*\rho_\vp,\ (\beta(u_f))_\vp=\beta(u_f)*\rho_\vp,\vsp
(Db^*(u))_\vp=(Db^*(u))*\rho_\vp,\ f_\vp=f*\rho_\vp,\earr$$
where $\rho_\vp(x)=\frac1{\vp^d}\,\rho\(\frac x\vp\)$, $x\in\rrd$, is a standard mollifier. Then, \eqref{e5.12a} yields
$$(u_f)_\vp-\lbb\Delta(\beta(u_f))_\vp+\lbb\,{\rm div}((Db^*(u))_\vp)=f_\vp,\ x\in\rrd,$$
and by the Green formula on $B^c_R$ we get
$$\barr{l}
\dd\int_{B^c_R}(u_f)_\vp\vf_ndx-\lbb\int_{B^c_R}
((\beta(u_f))_\vp\Delta\vf
+(Db^*(u))_\vp\cdot\nabla\vf)\eta_ndx\vsp
\qquad=\dd\int_{B^c_R}f_\vp\vf_ndx+\lbb\int_{B^c_R}(2(\beta(u_f))_\vp\nabla\vf
+(\vf Db^*(u_f))_\vp)\cdot\nabla\eta_n dx\vsp
\qquad+\lbb\dd\int_{B^c_R}(\beta(u_f))_\vp\Delta\eta_n\vf dx
-\lbb\int_{\pp B^c_R}(\beta(u_f))_\vp\frac{\pp\vf_n}{\pp\vec{n}}\,dS_R,\earr$$
because, by \eqref{e6.4a},  $\vf=0$ on $\pp B^c_R$. (Herein, $S_R$ is the surface measure on $\pp B^c_R$ and $\frac\pp{\pp \vec{n}}$ is the outward normal derivative to $B^c_R$.)\mk 

Since, as seen earlier, $\beta(u_f)\in H^1\cap L^\9$, letting $\vp\to0$ we get\newpage
\begin{equation}\label{e5.11a}
\barr{l}
\dd\int_{B^c_R} u_f\vf_ndx-\lbb\int_{B^c_R}(\beta(u_f)\Delta\vf+(D{\cdot}\nabla\vf)b^*(u_f))\eta_ndx\vsp 
\qquad=\dd\int_{B^c_R} f\vf_ndx+\lbb\int_{B^c_R}(2\beta(u_f)\nabla\vf+Db^*(u_f)\vf){\cdot}\nabla\eta_ndx\vsp 
\qquad+\lbb\dd\int_{B^c_R}\beta(u_f)\vf\Delta\eta_ndx-\lbb\dd\int_{\pp B^c_R}\wt{\beta(u_f)}\frac{\pp\vf_n}{\pp\vec{n}}\,dS_R.\earr\end{equation}
Here, we note that since $(\beta(u_f))_\vp\underset{\vp\to0}{\longrightarrow}\beta(u_f)$ in $H^1(\rrd)$, it follows that (along\sk\ a subsequence) $(\beta(u_f))_\vp\underset{\vp\to0}{\longrightarrow}\wt{\beta(u_f)}$ outside a set of Newton-capacity zero, where $\wt{\beta(u_f)}$ denotes a quasi-continuous version of $\beta(u_f)$ (see \cite[Definition~3.2 and Proposition 3.5]{22'}) and we recall that $S_R\in H\1(\rrd)$, hence it  does not charge sets of Newton-capacity zero. 

We have
\begin{equation}
	\nabla\eta_n(x)=\frac{2x}n\,\eta'\(\frac{|x|^2}n\).
\end{equation} 
This yields
$$|\nabla\eta_n(x)|\le\frac{4\sqrt{2}}{\sqrt{n}},\ \ff x\in\rrd,$$
and, similarly, we get
$$|\Delta\eta_n(x)|\le\frac2n\,(d|\eta'|_\9+4|\eta''|_\9),\ \ \ff x\in\rrd.$$
We know, by Lemma \ref{l6.2} in the Appendix and taking into account that $\frac{\pp\vf}{\pp\vec n}(x)=-\nabla\vf(x)\cdot\frac x{|x|}$ for $x\in\pp B^c_R$, that  for $0<\lbb<\lbb_0$ sufficiently small (but independent of $f$), $u_f\vf\in L^1$. 

Then, letting $n\to\9$ in \eqref{e5.11a}, for $\gamma:=\frac{b^*(u_f)}{\beta(u_f)}$, $\alpha_1=\alpha^N_1,$ $\alpha_2=\alpha^M_4$,  we~get 
\begin{equation}\label{e5.11b}
\barr{rl}
\dd\int_{B^c_R} u_f\vf dx-\lbb\int_{B^c_R}\beta(u_f)(\Delta\vf+\gamma D\cdot\nabla\vf)dx\vsp
=\dd\int_{B^c_R} f\,\vf\,dx 
-\lbb\dd\int_{\pp B^c_R}\wt{\beta(u_f)}\,\frac{\pp\vf}{\pp\vec{n}}\,dS_R.\earr
\end{equation}
Recalling \eqref{e6.3}--\eqref{e6.4a} in the Appendix, we get\newpage
\begin{equation}\label{e5.12}
\barr{r}
\dd\int_{B^c_R}u_f\vf\,dx\le\int_{B^c_R}f\vf\,dx
-\lbb\alpha^2\,\exp(d-1)\int_{B^c_R}\beta(u_f)dx\vsp
+\lbb\alpha\exp(d-1)\(1-\dd\frac\alpha{\alpha^M_4|D|_\9}\)
\dd\int_{\pp B^c_R}\wt{\beta(u_f)}dS_R.
\earr\end{equation} 
On the other hand, since $u_\9\in\calp$ and $|u_f|_\9\le M$, we have by \eqref{e5.3a}, \eqref{e5.4b}
$$\barr{rcl}
\dd\int_{B^c_R}\beta(u_f)dx&\!\!\!\ge\!\!\!&\alpha^M_2\dd\int_{B^c_R} u_fdx
=\alpha^M_2-\alpha^M_3\dd\int_{B_R}u_f dx
\ge\alpha^M_2-\alpha^M_3\oo_dR^dM\vsp
\dd\int_{\pp B^c_R}\wt{\beta(u_f)}dS_R&\!\!\!\le\!\!\!&d\alpha^M_3M\oo_d R^{d-1}.\earr$$
Substituting into \eqref{e5.12}, yields 
$$\barr{r}
\dd\int_{B^c_R}u_f\vf\,dx\le
\dd\int_{B^c_R}f\vf\,dx-\lbb\alpha^2\exp(d-1)(\alpha^M_2-\alpha^M_3\oo_d R^dM)\vsp
+d\lbb\alpha\exp(d-1)\alpha^M_3M\oo_dR^{d-1}\(1-\frac\alpha{\alpha^M_4|D|_\9}\).\earr$$
Hence, if
\begin{equation}\label{e5.15aa} 
 \alpha(\alpha^M_2-\alpha^M_3\oo_d R^dM)\ge
  d\alpha^M_3M\oo_d R^{d-1}\(1-\dd\frac\alpha{\alpha^M_4|D|_\9}\),  \end{equation}
it follows that	
$$\int_{B^c_R} u_f\,\vf\,dx\le\int_{B^c_R}f\vf\,dx,$$
as claimed, in \eqref{e4.9}. 

On the other hand, recalling that $R=\frac{d-1}\alpha$,  \eqref{e5.15aa} is  implied by~\eqref{e5.7a}. Hence, Claim \ref{claim4.1} is proved.\end{proof} 
 
By \eqref{e4.8} and by Theorem \ref{t1.1} it follows that $\wt A$ is the generator of the semigroup $S(t)$ on the closed convex set $\calm\subset L^1$.

\begin{claim}\label{claim4.2} For each $\lbb>0$, the operator $(I+\lbb\wt A)\1:\calm\to\calm$ is compact in~$L^1$.
\end{claim}

\begin{proof} Let $\{f_n\}\subset\calm$ be bounded in $L^1$ and let $u_n=(I+\lbb\wt A)\1f_n,$ that is, $u_n\in D(A)\cap\calm$, 	
\begin{equation}\label{e4.10}
u_n-\lbb \Delta\beta(u_n)+\lbb\,\divv(Db(u_n)u_n)=f_n\mbox{ in }\cald'(\rrd).\end{equation}\newpage \n Equivalently, 
\begin{equation}\label{e4.11}
\beta(u_n)=\frac1\lbb\,(v^1_n+v^2_n),\end{equation} 
where
\begin{eqnarray}
-\Delta v^1_n&=&f_n-u_n\mbox{ in }\cald'(\rrd)\label{e4.12}\\[1mm]
-\Delta v^2_n&=&\divv(Db(u_n)u_n)\mbox{ in }\cald'(\rrd).\label{e4.13}
\end{eqnarray}
We have (see  \cite[Lemma A.11]{10})
\begin{eqnarray}
v^1_n&=&E*(f_n-u_n),\ \ \ \ \ \mbox{ a.e. in }\rrd,\label{e4.14}\\[1mm]
v^2_n&=&-\nabla E*(Db^*(u_n)),\mbox{ a.e. in }\rrd,\label{e4.15}
\end{eqnarray}
where
\begin{equation}\label{e4.15a}
E(x)=\left\{
\barr{lll}
\dd\frac1{(d-2)\oo_d|x|^{d-2}}&\mbox{ if }&d\ge3,\vsp\dd\frac{1}{2\pi}\log\frac1{|x|}&\mbox{ if }&d=2.\earr\right.\end{equation}
Assume first that $d\ge3$. Then,
\begin{equation}\label{e4.16a}
E\in M^{\frac d{d-2}},\ \nabla E\in M^{\frac d{d-1}}\end{equation}
and (see, e.g., \cite[p. 119]{21}) 
\begin{equation}\label{e4.16aa}
\|E*f\|_{M^p}\le\|E\|_{M^p}|f|_1,\ \ff f\in L^1,\end{equation}
where $\|\cdot\|_{M^p}$ is the norm \eqref{e1.8}. This yields
$$\barr{rcl}
\|v^1_n\|_{M^p}&\le&\|E\|_{M^p}|f_n-v_n|_1
\le2\|E\|_{M^p}|f_n|_1,\ p=\frac d{d-2},\sk\vsp
\|\nabla v^1_n\|_{M^{\frac d{d-1}}}&\le&\|\nabla E\|_{M^{d}{d-1}}|f_n-v_n|_1\le2\|\nabla E\|_{M^{\frac d{d-1}}}|f_n|_1,\earr$$
	and, therefore, taking into account that
$M^p\subset L^q\loc$ for $1<q<p$, we get for all $m>0$
\begin{equation}\label{e4.16}
\|v^1_n\|_{L^q(B_m)}+\|\nabla v^1_N\|_{L^q(B_m)}\le C^1_m|f_n|_1,\ \ff q\in\(1,\frac d{d-1}\),\end{equation}where $B_m=\{x\in\rrd;\ |x|<m\}.$ 
\n Similarly, we have by \eqref{e4.15} that 
\begin{equation}\label{e4.17}
\barr{r}
\|v^2_n\|_{L^q(B_m)}\le\|\nabla E\|_{M^{\frac d{d-1}}}|Db^*(u_n)|_1\le\|\nabla E\|_{M^{\frac d{d-1}}}|D|_\9|b|_\9|u_n|_1,\\ \ff q\in\(1,\frac d{d-1}\).\earr\end{equation}
Next, by \eqref{e4.13} we have
\begin{equation}\label{e4.18}
\hspace*{-4mm}\barr{r}
-\Delta(\psi v^2_n)=-2\divv(v^2_n\nabla\psi){+}3v^2_n\Delta\psi{+}\divv(\psi Db^*(u_n))
{-}(D{\cdot}\nabla\psi)b^*(u_n),\vsp \ff \psi\in C^\9_0(\rrd),\earr\end{equation}
which yields
\begin{equation}\label{e4.19}
\barr{lcl}
\nabla(\psi v^2_n)&=& \nabla^2E*(2v^2_n\nabla\psi)-\psi Db^*(u_n))\vsp&&+(3v^2_n\Delta\psi-(D{\cdot}\nabla\psi)b^*(u_n))*\nabla E.\earr\end{equation}
Taking into account that by the Calderon--Zygmund theorem (see, e.g.,\break \cite[p.~203]{9}) we have
\begin{equation}\label{e4.19a}
|\nabla^2E*f|_p\le C|f|_p,\ \ff f\in L^p,\ 1<p<\9.\end{equation}
we get by \eqref{e4.17}--\eqref{e4.18} the estimate
$$\|\nabla v^2_n\|_{L^q(B_m)}\le C^2_m|v_n|_1\le C^2_m|f_n|_1,\ \ff m>0,$$
for $1<q<\frac d{d-1}$. Then, combined with  \eqref{e4.16} and \eqref{e4.17} the latter yields, for $q\in\(1,\frac d{d-1}\)$ and $d\ge3$, 
\begin{equation}\label{e4.20}
\|v^1_n\|_{W^{1,q}(B_m)}+\|v^2_n\|_{W^{1,q}(B_m)}
\le C^3_m|f_n|_1,\ \ff m>0.\end{equation} 
Assume now that $d=2$. Since $|\nabla E|\in M^{\frac d{d-1}}$, we have by \eqref{e4.15}$$\|v^2_n\|_{M^2}\le\|\nabla E\|_{M^2}|DEb^*(u_n)|_1\le\|\nabla E\|_M|D|_\9|b|_\9|u_n|_1,$$
	and, therefore,
	\begin{equation}\label{e4.21}
\|v^2_n\|_{L^q(B_m)}\le C^4_m|f_n|_1,\ \ff m>0,\ 1<q<2.\end{equation}
Next, it follows by \eqref{e4.18} that
\begin{equation}\label{e4.22}
\barr{lcl}
\dd\int_{\rr^2}  v^2_n\psi_0dx
&=&\dd\int_{\rr^2}(2v^2_n\nabla\psi
-\psi b^*(u_n)D){\cdot}\nabla\theta\,dx\vsp&&+\dd\int_{\rr^2}(3v^2_n\Delta\psi -(D{\cdot}\nabla\psi)b^*(u_n))\theta\,dx,\earr
\end{equation}
where $\psi_0\in C^\9_0(\rrd)$ and $\theta$ is the solution to  the elliptic boundary value problem
$$-\Delta\theta=\psi_0\mbox{ on }\calo;\ \theta=0\mbox{ on }\pp\calo.$$
Herein, $\calo$ is a bounded smooth subset of $\rrd$ such that $support\ \psi\subset\calo.$ 
By the Agmon--Douglas--Nirenberg theorem (see, e.g.,  \cite[p.~278]{13})
$$\|\theta\|_{W^{2,p}(\calo)}\le C\|\psi_0\|^p_{L^p(\calo)},\ p\ge 2,$$
while by the Morrey theorem (\cite[p.~282]{13}) we have
$$\|\nabla\theta\|_{L^\9(\calo)}\le C\|\psi_0\|_{L^p(\calo)}.$$
Then, taking into account that by \eqref{e4.21}, $v^2_n\in L^q\loc$, for all $1<q<2,$ it follows by \eqref{e4.22} that
$$\int_\calo\psi_0 v^2_n\,dx\le C\|\psi_0\|_{L^p(\calo)}|u_n|_1,\ \ff\psi_0\in C^\9_0(\calo),$$
and, therefore,
$$\|\psi_0 v^2_n\|_{L^p(\rr^2)}\le C|u_n|_1,\ \ff\psi_0\in C^\9_0(\rrd).$$
In particular, it follows that
$$\|v^2_n\|_{L^2(B_m)}\le C_m|u_n|_1,\ \ff m>0,$$
and since by \eqref{e4.16} 
$$\|v^1_n\|_{L^q(B_m)}\le C_m|u_n|_1,\ \ff m>0,$$
it follows by \eqref{e2.2a} that
$$\|b(u_n)u_n\|_{L^2(B_m)}\le C_m|u_n|_1\le C_m|f_n|_1,\ \ff m>0.$$
Hence, the right hand side part of \eqref{e4.18} is of the form $g^1_n+\divv\,g^2_n$, where
$$|g^1_n|_2+|g^2_n|_2\le C|f_n|_1,$$
and so $\psi v^2_n\in H^1$ and
$$\|\psi v^2_n\|_{H^1}\le C|f_n|_1$$
and, in particular, we have the estimate
\begin{equation}\label{e4.23}
\|\nabla v^2_n\|_{L^2(B_m)}\le C_m|f_n|_1,\ \ff m>0.\end{equation}
Then, by \eqref{e4.16}, \eqref{e4.20}, \eqref{e4.21}, \eqref{e4.23} we have
$$\|v^1_n\|_{W^{1,q}(B_R)}+\|v^2_n\|_{W^{1,q}(B_R)}\le C_R|f_n|_1,\ \ff R>0,$$
for $1<q<\frac d{d-1}$ and $d\ge2$. Then, by \eqref{e4.11} we get
	$$\|\beta(u_n)\|_{W^{1,q}(B_m)}\le C_m|f_n|_1,\ \ff m>0.$$  
Hence, ${\{}\beta(u_n)\}$ is compact in $L^1\loc$. Therefore, on a subsequence, again denoted $\{n\}$, we have
\begin{equation}\label{e4.24}
\beta(u_n)\to\eta\mbox{ strongly in $L^1\loc$ and a.e. on $\rrd$}.\end{equation}
Since $\beta$ is strictly monotonically increasing on $(0,\9)$ it follows that
\begin{equation}\label{e4.25}
u_n(x)\to\beta\1(\eta(x)),\mbox{ a.e. }x\in\rrd.
\end{equation}
On the other hand, {$\{u_n\}$ is bounded in $L^\9$ and, therefore, weak$^*$--compact.}  
Then, by \eqref{e4.25} it follows that $\{u_n\}$ is compact in $L^1\loc$ and, for $n\to\9$,
\begin{equation}\label{e4.26}
u_n\to u\mbox{ in }L^1\loc.\end{equation}
Since $f_n\in\calm$, it follows by \eqref{e4.9} that $u_n$, $u\in\calm$. Therefore, since for every $k\in\nn$, $\{\vf\le k\}$ is compact and
$$\barr{ll}
\dd\int_{B^c_R}|u-u_n|dx\!\!\!
&\le\dd\frac1k\int_{B^c_R\cap\{\vf\ge k\}}|u-u_n|\vf\,dx
+\int_{\{\vf\le k\}}|u-u_n|dx\vsp 
&\le\dd\frac2k\int_{B^c_R}u_0\vf\,dx+\int_{\{\vf\le k\}}|u-u_n|dx,\ \ff n\in\nn,\earr$$
 \eqref{e4.26} implies that $u_n\to u$ in $L^1$. Hence, Claim \ref{claim4.2} follows.
\end{proof}

Since $(I+\lbb\wt A)\1$ is compact on $\calm$, it follows that the trajectory $\gamma(u_0)$ is compact in $L^1$ (see \cite{15} and \cite[p.~207, Theorem~6.6]{1}) and, therefore,  $\oo(u_0)\ne\emptyset$ for each $u_0\in\Sigma_M$ and Lemma \ref{l4.2} is proved.
\end{proof}
%. Since $u_0$ satisfies \eqref{e4.4}, it is in $\calm_N$ for $N$ sufficiently large and, therefore, $\oo(u_0)\ne\emptyset$.

%{\begin{remark}	\label{r4.2} \rm 
%	Analyzing the proof, we see that, under Hypotheses (i)--(iii), $$\oo(u_0)\ne\emptyset\mbox{ for all }u_0\in\calk\cap\calp,$$
%satisfying \eqref{e4.4} if one assumes that $\beta(r)\ge\alpha_r\,r$, $\ff r\ge0$. Indeed, in this case it follows by \eqref{e4.25} via the Dunford--Pettis theorem that $\{u_n\}$ is weakly compact in $L^1_{\rm loc}$ without assuming that $\{u_n\}$ is bounded in $L^\9$, that is, Hypothesis \eqref{e4.3b} is no longer necessary.\end{remark}}

\bk\n{\it Proof of Theorem {\rm\ref{t4.1}}} ({\it continued}).  In particular, it follows by Lemma \ref{l4.2} that $\oo(u_0)\ne\emptyset$. By Theorem \ref{t3.1}, part \eqref{e3.2}, we have 
\begin{equation}\label{e4.27}
\hspace*{-3mm}\barr{r}
{}_{H\1}(S(t)u_0,\psi)_{H^1}=(S(t)u_0,\psi)_2
=(u_0,\psi)_2-\!\!\dd\int^t_0\!\!\!{}_{H\1}(A^*S(s),\psi)_{H^1}ds\\
=(u_0,\psi)_2
-\dd\int^t_0ds\int_\rrd(\nabla\beta(S(s)u_0)
-Db^*(S(s)u_0)){\cdot}\nabla\psi\,dx,\\\hfill \ff t\ge0,\ \ff\psi\in C^\9_0(\rrd).\earr\end{equation} 
We also have
\begin{claim}\label{claim4.3}
\begin{equation}\label{e4.28}
\barr{r}
\dd\int_\rrd  g(S(t)u_0)dx+\int^t_0 |\nabla\beta(S(t))|^2_2dt
\le\int_\rrd  g(u_0)dx\vsp
\qquad
\le|\beta(u_0)|_\9|u_0|_1,\   \ff t\ge0,\earr\end{equation}
where $g(r)=\int^r_0\beta(s)ds,\ \ff r\in\rr.$
\end{claim}

\begin{proof} By \eqref{e3.2} we have, for $u(t)=S(t)u_0$, $t\ge0$,
		$$\barr{l}
	\dd\frac{d^+}{dt}\int_\rrd g(u(t,x))dx
	+\dd\int_\rrd|\nabla\beta(u(t,x))|^2dx\vsp
	\qquad=\dd\int_\rrd b^*(u(t,x))D(x)\cdot\nabla\beta(u(t,x))dx
	=\dd\int_\rrd D(x){\cdot}\nabla \wt g(u(t,x))dx\vsp
		\qquad=-\dd\int_\rrd\divv(D(x))\wt g(u(t,x))dx\le0,\ \ff t\ge0,
	\earr$$
	where $\wt g(r)=\int^r_0b^*(s)\beta'(s)ds,\ \ff r\in\rr$. %Moreover, $\frac{d^+}{dt}=\frac d{dt}$ on $[0,\9)\setminus\caln$, where $\caln$ is at most one countable subset of $(0,\9).$ 
	Then, integrating on $(0,t)$ we get \eqref{e4.28}, as claimed. 
\end{proof}

%Once again, by the Sobolev--Gagliardo--Nirenberg embedding theorem   it follows also by \eqref{e4.28} that
%$$\int^\9_0|\beta(u(s))|^2_{p^*}ds\le C|u_0|^2_2$$
%if $d>2$ and $p^*=\frac{2d}{d-2}$, while for $d=2$, 
%$$\int^\9_0\|\beta(u(t))\|^2_{L^p(B_R)}dt\le C^p_m|u_0|^2_2,\ \ff p\ge2,\ m>0,$$
%where $B_m=\{x\in R^2;\,|x|\le m\}.$ 
%Then, by \eqref{e4.28}--\eqref{e4.30} it follows that

Taking into account that $|u(t)|_\9\le M,\ \ff t\ge0,$ it follows by \eqref{e4.28} that
\begin{equation}\label{e4.29}
\int_\rrd\!(\nabla\beta(S(s)u_0)-Db^*(S(s)u_0)){\cdot}\nabla\psi\,dx\in L^1(0,\9),\, \ff\psi\in C^\9_0(\rrd),\end{equation}
because, by \eqref{e4.3},
$$|b^*(S(s)u_0)|\le\alpha^M_1|\beta(S(s)u_0)|,\mbox{ a.e. on }(0,\9)\times\rrd.$$
Let $v=\lim\limits_{n\to\9}S(t_n)u_0$ in $L^1$, where $t_n\to\9$. By \eqref{e4.27} we have 
\begin{equation}\label{e4.30}
\barr{ll}
\dd\int_\rrd v\psi\,dx=\!\!\!\dd\int_\rrd u_0\psi\,dx-\!\!\!\dd\int^\9_0ds\!\!\int_\rrd\!\!
(\nabla\beta(S(s)u_0){-}Db^*(S(s)u_0)){\cdot}\nabla\psi\,dx,\\\hfill \ff\psi\in C^\9_0(\rrd).\earr\end{equation}
This means that $v$ is independent of the sequence $\{t_n\}\to\9$ and so the set $\oo(u_0)$ is single-valued. In other words, there exists
\begin{equation}\label{e4.32a}
u_\9=\lim_{t\to\9}S(t)u_0\mbox{ in }L^1,\end{equation}as claimed. 

Since $|S(t)u_0|_\9\le|u_0|_\9\le M,\ \ff t\ge0$, it follows also that $u_\9\in L^\9\cap L^1$.\mk 

Let us prove now that $u_\9$ is a solution to equation \eqref{e4.5}.\mk

 For $\psi\in C^\9_0(\rrd)$ arbitrary but fixed we set	
\begin{equation}\label{e5.46a}
f_\psi(t)=(S(t)u_0,\psi)_2,\ \ff t\in[0,\9).\end{equation}
As seen above in   \eqref{e4.27}, $f_\psi\in C^1[0,\9),$ and
\begin{equation}\label{e4.31}
f'_\psi(t)=\int_\rrd(\beta(S(t)u_0)\Delta\psi+
(D{\cdot}\nabla\psi)b^*(S(t)u_0)dx,\ \ff t\ge0,\end{equation}
while, by   \eqref{e5.46a}, $f_\psi(t)$ has a finite limit as $t\to\9.$ Moreover,  by \eqref{e4.31} it follows that
\begin{equation}\label{e4.32}
\barr{r}
|f'_\psi(t)-f'_\psi(\bar t)|
\le\dd\int_\rrd(|\beta(S(t)u_0)-\beta(S(\bar t)u_0)|\,
|\Delta\psi|\vsp\qquad+|D{\cdot}\nabla\psi|\,|b^*(S(t)u_0)
-b^*(S(\bar t)u_0)|)dx,\ \ff t,\bar t\ge0.\earr\end{equation}
Taking into account that, for $t\ge\bar t\ge0$,
\begin{equation}\label{e5.48z}
	|S(t)u_0-S(\bar t)u_0|_1\le|S(t-t_0)u_0-u_0|_1\le\delta(t-t_0),
\end{equation}
where $\delta(r)\to0$ as $r\to0$ and that, by \eqref{e5.4b}--\eqref{e5.5a},
$$\barr{rcl}
|\beta(S(t)u_0)-\beta(S(\bar t)u_0)|_1&\le&\alpha^M_3|S(t)u_0-S(t)\bar u_0|_1\vsp 
|b^*(S(t)u_0)-b^*(S(\bar t)u_0|_1
&\le&\alpha^M_4
|\beta(S(t)u_0)-\beta(S(\bar t)u_0)|_1,\earr$$
we see by \eqref{e4.31}, \eqref{e5.48z} that $f'_\psi$ is uniformly continuous on $[0,\9)$.\mk

 Then, by Barbalat's lemma (see \cite{23z}),
$$\lim_{t\to\9}f'_\psi(t)=0.$$
By \eqref{e4.31} and \eqref{e4.4a}, this yields
$$\int_\rrd(\beta(u_\9)\Delta\psi+(D\cdot\nabla\psi)b^*(u_\9))dx=0$$and, since $\psi$ is arbitrary in $C^\9_0(\rrd)$, we get \eqref{e4.5}, as claimed.\hfill$\Box$

\subsection{The uniqueness of the stationary  solution $u_\9$}\label{s5.2}

%\bk\n Herein, assume further that $D\in L^1\cap L^\9$.  

We recall first that $u_\9\in L^1\cap L^\9\subset\bigcap\limits_{p\ge1}L^p$ and 
\begin{equation}\label{e4.33}
	-\Delta\beta(u_\9)=-\divv(Db^*(u_\9))\mbox{ in $\cald'(\rrd)$},
\end{equation}
which yields (see \cite[Lemma A.11]{10})
\begin{equation}\label{e4.37a}
\beta(u_\9)=-E*(\divv Db^*(u_\9)),\mbox{ a.e in }\rrd.\end{equation}
\n (Here, $E$ is given by \eqref{e4.15a}.) %{e5.18}
Therefore,
$$\beta(u_\9)=\nabla^2E*Db^*(u_\9),\mbox{ a.e. in }\rrd.$$
Then, by the Calderon--Zygmund theorem, we have (see \eqref{e4.19a})
\begin{equation}\label{e4.37aa}
|\nabla\beta(u_\9)|_p\le C_p|Db^*(u_\9)|_p\le C_p|D|_\9|b|_\9|u_\9|_p,\ \ff p\in(1,\9).\end{equation}
Hence, $\beta(u_\9)\in W^{1,p},\ \ff p>1$. Moreover, if $u^1_\9,u^2_\9\in L^1\cap L^\9$  are two solutions to \eqref{e4.33}, 
we have %by the Sobolev--Gagliardo--Nirenberg theorem
$$\barr{lcl}
|\beta(u^1_\9)-\beta(u^2_\9)|_p
&\le& C_p|D|_\9|b^*(u^1_\9)-b^*(u^2_\9)|_p\vsp
&\le& C_p\wt\alpha_2|D|_\9|\beta(u^1_\9)-\beta(u^2_\9)|_p,
\earr$$
for $p>1$, and $\wt\alpha=\sup\{(b'(r)r+b(r))(\beta'(r))\1;
0<r\le\max(|u^1_\9|_\9,|u_\9|_\9)\}$. 
%$\frac1{p^*}=\frac1p-\frac1d,\ \frac1{(p^*)'}=1+\frac1d-\frac1p.$
Hence, if 
\begin{equation}\label{e4.34}
C_p\wt\alpha_2|D|_\9<1,\end{equation}
it follows that $ \beta(u^1_\9)-\beta(u^2_\9)=0,$ a.e. on $\rrd$, which implies that  $u^1_\9=u^2_\9$. Hence, a first conclusion for equation \eqref{e4.33} is that, if \eqref{e4.34} holds, it has at most one solution $u_\9\in L^\9\cap L^1$ if $|D_|\9\le\alpha$, where $p>1$, %(p^*)'=\frac{dp}{(d+1)p-d},$ $p\in(1,d)$, 
and $\alpha$ is independent of $D$ and $\beta$.

On the other hand, if $v\in L^1\cap L^\9$ is a solution to the equation 
\begin{equation}\label{e4.35}
-\Delta\beta(v)+\divv(Db(v)v)=0\mbox{ in }\cald'(\rrd),\end{equation} 
we see that the rescaled function $v_\nu(x)=v(\nu x),$ $\nu>0$, is the solution to the equation
$$-\Delta\beta(v_\nu)+\frac1\nu\,\divv(D(\nu x)b(v_\nu)v_\nu)=0\mbox{ in }\cald'(\rrd),$$
and so, for $\nu>\nu_0>0$ suitable large $v_\nu$, it is the unique solution to this equation. We may infer, therefore, that equation \eqref{e4.35} has at most one solution $v\in L^1\cap L^\9$. On the other hand, the existence of a solution $u_\9$ follows under hypotheses of Theorem \ref{t4.1} and it is given by \eqref{e4.4a}, where $u_0\in\Sigma_M$. 
Then, we have

\begin{proposition}\label{p5.3} Assume that Hypotheses {\rm(k)--(kkk)}  
	hold. 
	%and that, in addition,   $D\in L^1\cap {L^\9}$. 
Then, the stationary NFPE   \eqref{e4.5} has at most one solution $u_\9\in L^\9\cap\calp.$ 

If, in addition, hypotheses of Theorem {\rm\ref{t4.1}} holds, then $u_\9$ given by \eqref{e4.4a} is the unique solution to \eqref{e4.5}.
\end{proposition}

The solution $u_\9$ to equation {\eqref{e4.5}} can be interpreted as an invariant absolutely con\-ti\-nuous measure of the process $X(t)$ defined by the McKean--Vlasov equation \eqref{e1.2}. %the non-Gaussian distribution of the equilibrium state of the \FP\ flow. 
It should be also mentioned that by 
%\eqref{e4.16a}--\eqref{e4.16aa} and  %\eqref{e4.37a}--
\eqref{e4.37aa} it follows that 
	 $\beta(u_\9)\in W^{1,p}$, $\ff p>1$  and, since $\beta\1\in C^1[0,M]$, this yields
	 \begin{equation}\label{e5.54z}
	 	u_\9\in W^{1,p}\cap L^\9,\ \ff p>1.
	 	\end{equation}
 	%\loc,\ \ff p\in\mbox{$\(1,\frac d{d-1}\)$}.$$
 
%\subsection{Applications to the McKean--Vlasov equation \eqref{e1.2}}\label{s5.3} 
 
%\begin{theorem}\label{t5.3'}Under Hypotheses of Theorem {\rm\ref{t4.1}},
%	\begin{itemize}
%		\item[\rm(i)] There exists a stationary probabilistically weak solution $X(t)$, $t\ge0$, to the McKean--Vlasov equation \eqref{e1.2}.  
%		\item[\rm(ii)] Let $X^i(t),\ t\ge0,\ i=1,2$, be two stationary probabilistically weak solutions to \eqref{e1.2},that is, both satisfy \eqref{e1.2} with $(\calf^i_t)$-Wiener processes $W^i(t)$, $t\ge0$, on probability spaces $(\ooo^i,\calf^i,\mathbb{P}^i)$ equipped with normal filtrations $\calf^i_t$, $t\ge0$, with 
%		$$\call_{X^i(t)}=u^i_\9(x)dx,$$
%		such that $u^i_\9\in L^\9$. Then,
%		$$\mathbb{P}^1\circ(X^1)\1=\mathbb{P}^2\circ(X^2)\1,$$
%		in particular, $u^1_\9=u^2_\9$.		\end{itemize}		\end{theorem}
	
%	\begin{proof}   Let $u_\9$ be as in Theorem \ref{t4.1}. Then, the assertion (i) follows immediately from the Figalli--Trevisan superposition principle  (see \cite{17y}, \cite{28y}). %\cite[Section~2]{3}.
		
%As regards the proof of (ii), it is completely analogous to that of Thereom 6.5 in \cite{9}, and so it is omitted.		\end{proof}
 
 \subsection{The case of gradient drift $D$}\label{s5.4}
 
 \n Assume herein, under Hypotheses (k)--(kkk), that
 \begin{equation}\label{e5.48a} D=-\nabla\Phi_0,
 \end{equation}	
 where 	 
 \begin{equation} \label{e5.48aa}
 \barr{c}
 \Phi_0\in W^{1,\9}_{\rm loc}(\rrd),\ \ \nabla\Phi_0\in L^\9(\rrd;\rrd),\vsp %\Delta\Phi_0\in L^1\cap L^2,\vsp
 \Delta\Phi_0(x)\le0,\ \ \mbox{a.e. }x\in B^c_R,\ R=\dd\frac{4(d-1)}{\alpha_0\alpha^M_1},\vsp
 \nabla\Phi_0(x)\cdot x\ge-\alpha_0|x|,\ \ \ff x\in B^c_R.\earr\end{equation}
A simple example of such $\Phi_0$ is the radial symmetric function 
$$\Phi_0(x)=\vf_0(|x|),\ \ff x\in\rrd,$$
where
$\vf_0\in W^{1,\9}(0,\9),\ \vf'_0\in L^\9(0,\9),$
is such that
$$\vf'_0(r)\ge\alpha_0,\ \ \vf''_0(r)\ge0,\ \ \ff r\in(0,\9).$$
Then, by Theorem \ref{t4.1} we have

\begin{corollary}\label{c5.4} Let $D$, $\beta$, $b$ satisfy Hypotheses {\rm(k)--(kkk)} and  \eqref{e5.48a}--\eqref{e5.48aa}. Then, under conditions \eqref{e5.7a}--\eqref{e4.4} it follows that \eqref{e4.4a} holds.
	% for all $u_0\in\Sigma_M\cap\calk\cap\calp$, which satisfy \eqref{e4.4}.
\end{corollary}

\n(We recall that in \cite{7} such a result was established under the additional condition \eqref{e1.5}.)

\subsection{Applications to the McKean--Vlasov equation \eqref{e1.2}}\label{s5.3} 

\begin{theorem}\label{t5.3'}Under Hypotheses of Theorem {\rm\ref{t4.1}},
	\begin{itemize}
		\item[\rm(i)] There exists a stationary probabilistically weak solution $X(t)$, $t\ge0$, to the McKean--Vlasov equation \eqref{e1.2}.  
		\item[\rm(ii)] Let $X^i(t),\ t\ge0,\ i=1,2$, be two stationary probabilistically weak solutions to \eqref{e1.2},that is, both satisfy \eqref{e1.2} with $(\calf^i_t)$-Wiener processes $W^i(t)$, $t\ge0$, on probability spaces $(\ooo^i,\calf^i,\mathbb{P}^i)$ equipped with normal filtrations $\calf^i_t$, $t\ge0$, with 
		$$\call_{X^i(t)}=u^i_\9(x)dx,$$
		such that $u^i_\9\in L^\9$. Then,
		$$\mathbb{P}^1\circ(X^1)\1=\mathbb{P}^2\circ(X^2)\1,$$
		in particular, $u^1_\9=u^2_\9$.
	\end{itemize}
\end{theorem}

\begin{proof}   Let $u_\9$ be as in Theorem \ref{t4.1}. Then, the assertion (i) follows immediately from the Figalli--Trevisan superposition principle  (see \cite{17y}, \cite{28y}). %\cite[Section~2]{3}.
	
	As regards the proof of (ii), it is completely analogous to that of Thereom 6.5 in \cite{9}, and so it is omitted.
\end{proof}

\section{Appendix}\label{s5}
\setcounter{equation}{0}

We shall assume here that $D\in L^\9(\rrd;\rrd)$ satisfies condition \eqref{e4.2}. Let $\gamma\in H^1(\rrd)$ be such that
\begin{equation}\label{e6.2}
	0<\alpha_1\le\gamma(x)\le\alpha_2,	
\end{equation}
where $\alpha_1,\alpha_2>0$.   

Consider the function 
\begin{equation}\label{e6.1}
\vf(x)=\exp(\alpha|x|)-c|x|-c_0,\ \ff x\in\rrd,	
\end{equation}
where $c>0$ and $c_0$ will be made precise later, and $0\le\alpha\le\frac14\,\alpha_0\alpha_1$, with $\alpha_0$ as~in~\eqref{e4.2}. 
 
Let, $B_R=\{x\in\rrd;\,|x|<R\}$, $B^c_R=R^d\setminus B_R$, where $R=\frac{d-1}\alpha.$\sk 
	
\begin{lemma}\label{l6.1} Let
$$c=\frac{\alpha^2\exp(d-1)}{\alpha_2|D|_\9},\  c_0=\exp(d-1)\(1-\frac{\alpha(d-1)}{\alpha_2|D|_\9}\).$$ Then,
\begin{eqnarray}
&\Delta\vf(x)+\gamma(x)D(x)\cdot\nabla\vf(x)\le-\alpha^2\exp(d-1),\mbox{ a.e. }x\in B^c_R.\label{e6.3}\\%[2mm]
%&\barr{r}
%\nabla\vf(x)\cdot x\le(d-1)\exp(d-1)\(1-\dd\frac{\alpha_0\alpha_1}{4\alpha_2|D|_\9}\),\vsp \ff x\in\pp B_R=\{x;\,|x|=R\},\earr\label{e6.3prim}\\[2mm]
&\vf(x)=0,\ \ff x\in\pp B_R.\label{e6.4a}
\end{eqnarray}
\end{lemma}

\begin{proof} We have 
\begin{eqnarray*}
\nabla\vf(x)&=&\frac x{|x|}(\alpha\exp(\alpha|x|)-c),\ x\in \rrd,\\%[2mm]
\Delta\vf(x)&=&\frac{d-1}{|x|}
(\alpha\exp(\alpha|x|)-c)
+\alpha^2\exp(\alpha|x|),\ x\in\rrd.
\end{eqnarray*}
	This yields, for $x\in B^c_R$, 
\begin{equation*}
\barr{ll}
\Delta\vf(x)+\gamma(x) D(x){\cdot}\nabla\vf(x)\vsp
\quad=\dd\frac{d{-}1}{|x|}(\alpha\exp(\alpha|x|){-}c){+}\alpha^2\exp(\alpha|x|)  {+}\gamma(x)\(\!D(x){\cdot}\dd\frac x{|x|}\)\!
(\alpha\exp(\alpha|x|){-}c)\vsp
\quad\le\dd\frac{d-1}{|x|}(\alpha\exp(\alpha|x|)-c)
+\alpha^2\exp(\alpha|x|) -\alpha\alpha_0\alpha_1\exp(\alpha|x|)+c|D|_\9\alpha_2\\
\quad=\alpha\exp(\alpha|x|)
\(\dd\frac{d{-}1}{|x|}-(\alpha_0\alpha_1-\alpha)\)+c|D|_\9\alpha_2-\dd\frac{c(d{-}1)}{|x|}.
\earr\end{equation*}
But, we have, since $\alpha\le\frac14\,\alpha_0\alpha_1$, that
$$\barr{l}
\alpha\exp(\alpha|x|)\(\dd\frac{d-1}{|x|}-(\alpha_0\alpha_1-\alpha)\)\\
\qquad
\le\dd\alpha\exp(\alpha|x|)\(\frac{d-1}{|x|}-\alpha\)
-2\alpha^2\exp(\alpha|x|).
\earr$$
Hence
\begin{equation}\label{e6.4}
\barr{ll}
\Delta\vf+\gamma D\cdot \nabla\vf\!\!\!
&\le \(c\alpha_2|D|_\9-2\alpha^2\exp(\alpha|x|)\)\sk\\
&\le-\alpha^2\exp(\alpha|x|) \le-\alpha^2\exp(d-1)\earr
\end{equation}
for
$|x|\ge R=\frac{d-1}{\alpha}$ if
\begin{equation*}\label{e6.5}
c=\frac{\alpha^2\exp(d-1)}{\alpha_2|D|_\9}, \end{equation*}
and so \eqref{e6.3} follows. 
It is also easily seen that \eqref{e6.4} holds for $c$ and $c_0$ chosen as above.
\end{proof}\newpage

\begin{lemma}\label{l6.2} Consider the situation of Theorem {\rm\ref{t4.1}} and assume also that
	\eqref{e5.10a} holds. Let $f\in L^1\cap L^\9$, {$f\ge0$}, such that $\exp(\alpha|x|)f\in L^1$, where $\alpha>0$. Then, for $0<\lbb\le\lbb_0$
	with $\lbb_0$ sufficiently small, it follows that
	\begin{equation}
		\label{e6.7}
	u_f\exp(\alpha|x|)\in L^1.
	\end{equation}
	\end{lemma}
	
	\begin{proof} First, we note that% by Lemma \ref{l3.1} it follows that
		\begin{equation}
\label{e6.8}
u_f\in H^1\cap L^1\cap L^\9,\ \beta(u_f)\in H^1.
\end{equation} 	
\n Taking into account that, by (k)--(kk) and \eqref{e6.8},

\begin{equation}
\label{e6.8'} 
{\rm div}(Db^*(u_f))=(b^*)'(u_f)D\cdot\nabla u_f+b^*(u_f){\rm div}\,D\in L^1\cap L^2,
\end{equation}
we also get
\begin{equation}
\label{e6.8aaa} 
\Delta\beta(u_f)\in L^1\cap L^2.
\end{equation}
		
If $v=\beta(u_f)$, we may rewrite equation \eqref{e5.12a} as
{\begin{equation}\label{e6.9b} 
	\beta\1(v)-\lbb\Delta v+\lbb\,{\rm div}(D\wt b^*(v))=f,\end{equation}}
where $\wt b^*(r)=b^*(\beta\1(r)),\ \ff r\in\rr$. 

\n Let $D_k(x)=\eta_k(x)D(x)$, where $\eta_k(x)=\eta\(\frac{|x|^2}k\)$, $\eta\in C^1[0,\9)$, $0\le\eta\le1$, $\eta(r)=1$, $\ff r\in[0,1]$, $\eta(r)=0$, $\ff r\ge2$. Clearly, we have
	$$\barr{c}
	|D_k|\in L^\9\cap L^2,\ 
	|D_k(x)|\le|D(x)|,\ \dd\lim_{k\to\9}D_k(x)=D(x),\mbox{ a.e. }x\in\rrd,\vsp 
	{\rm div}\,D_k\in L^2.%,\ D_k(x)\cdot x\le0,\mbox{ a.e. }x\in\rrd.
	\earr  $$
	Moreover, if $v_k$ is the solution to
	$$\beta\1(v_k)-\lbb\Delta v_k+\lbb\,{\rm div}(D_k\wt b^*(v_k))=f,$$
{we see that $\{v_k\}$ is bounded in $H^1$ and $\{\Delta v_k\}$ is bounded in $L^2$.} Hence, we have, for $k\to\9$,
\begin{equation}\label{e6.9a}
v_k\ \to\ v\ \ \mbox{weakly in $H^1$ and  strongly in ${H^1_{\rm loc}}$}\end{equation}
For $w_k=\exp(\alpha|x|)v_k$, we have  $v_k=w_k\exp(-\alpha|x|)$, so  
\begin{equation}\label{e6.8a}
\barr{r}
\exp(\alpha|x|)\beta\1(\exp-(\alpha|x|)w_k)-\lbb\exp(\alpha|x|)\Delta(\exp(-\alpha|x|)w_k)\vsp
+\lbb\exp(\alpha|x|){\rm div}(D_k\wt b^*(\exp(-\alpha|x|)w_k))=\exp(\alpha|x|)f,\earr
\end{equation}
(In the following, we shall simply write $w$ instead of $w_k$.) 

For $R=\frac{d-1}2$ as in Theorem \ref{t4.1} and $x\in B^c_R$ we have, since
$$\barr{l}
\nabla\exp(-\alpha|x|)=-\alpha\dd\frac x{|x|}\exp(-\alpha|x|)\vsp
\Delta\exp(-\alpha|x|)=\dd\frac{d-1}{|x|}
(-\alpha\exp(-\alpha|x|))
+\alpha^2\exp(-\alpha|x|),\earr$$
that 
$$\barr{l}
\exp(\alpha|x|)
\Delta(w\exp(-\alpha|x|))\vsp
\quad=\Delta w+2\exp(\alpha|x|)
\nabla w\cdot\nabla(\exp(-\alpha|x|))+\exp(\alpha|x|)w\Delta(\exp(-\alpha|x|))\vsp
\quad=\Delta w-2\alpha\nabla w\cdot\dd\frac x{|x|}-\exp(\alpha|x|)w\(\dd\frac{d{-}1}{|x|}\,
\alpha\exp(-\alpha|x|)-\alpha^2\exp(-\alpha|x|)\)\vsp\quad=\Delta w-\alpha\(\nabla w\cdot\dd\frac x{|x|}\)-\alpha\,{\rm div}\(\dd\frac x{|x|}\,w\)+\alpha^2 w.
\earr$$
Furthermore, 
$$\barr{l}
\exp(\alpha|x|){\rm div}(D_k\wt b^*(w\exp(-\alpha|x|)))
={\rm div}(\exp(\alpha|x|)D_k\wt b^*(w\exp(-\alpha|x|)))\\
\qquad\qquad-\(\alpha\,\dd\frac x{|x|}\exp(\alpha|x|)\cdot D\wt b^*(w\exp(-\alpha|x|))\).
\earr$$
Hence, by \eqref{e6.8a} on $B^c_R$,
$$\barr{l}
\exp(\alpha|x|)\beta\1(\exp(-\alpha|x|)w)-\lbb
\Delta w+\lbb\,{\rm div}(\exp(\alpha|x|)D_k
\wt b^*(\exp(-\alpha|x|)w))\\
\qquad 
-\lbb\alpha^2w-\lbb\alpha\exp(\alpha|x|)\wt b^*
(w\exp(-\alpha|x|)
\(\dd\frac x{|x|}\cdot D_k\)\\
\qquad 
+\lbb\alpha\,{\rm div}\(\dd\frac x{|x|}\,w\)
+\lambda\alpha\(\nabla w\cdot\dd\frac x{|x|}\)
=\exp(\alpha|x|)f.\earr$$
Next, we consider the equation

\begin{equation}\label{e6.10}
\hspace*{-4mm}\barr{l}
\exp(\alpha|x|)\beta\1(\exp(-\alpha|x|)w^*)
-\lbb\Delta w^*\vsp
\qquad+\lbb\,{\rm div} (\exp(\alpha|x|)D_k\wt b^*(\exp(-\alpha|x|)w^*))-\lbb\alpha^2w^*\vsp
\qquad
+\lbb\alpha\,{\rm div}\(\dd\frac x{|x|}\,w^*\)-\lbb\alpha\exp(\alpha|x|)\wt b^*(w^*\exp(-\alpha|x|)
\(\dd\frac x{|x|}\cdot D_k\) \vsp
\qquad+\lambda\alpha\(\nabla w^*\cdot\dd\frac x{|x|}\)=\exp(\alpha|x|)f\mbox{ on }B^c_R,\vsp
w^*=w_0 \mbox{ on }\pp B^c_R,\earr\end{equation}
where  
$B^c_R=\{x;\,|x|>1\}$ and $w_0=w|_{\pp B^c_R}$ is the trace of $w$ on $\pp B^c_R$.	\newpage 

To complete the proof of Lemma \ref{l6.2}, we shall prove first that \eqref{e6.10} has a unique solution $w^*\in H^1(B^c_R)$. 
To this end, we shall homogenize the boundary value elliptic problem \eqref{e6.10} by taking $w^*=z+\theta$, where $\theta=w\calx$ and $\calx\in C^\9_0(\rrd)$ is a cut-off function such that $\calx=1$ on $\pp B^c_R$. 
Then, \eqref{e6.10} reduces to
\begin{equation}
\label{e6.13}
%\hspace*{-10mm}
\barr{l}
\exp(\alpha|x|)\beta\1(\exp(-\alpha|x|))(z+\theta)
-\lbb\Delta z\vsp 
\qquad+\lbb\,{\rm div}(\exp(\alpha|x|)D_k
\wt b^*(\exp(-\alpha|x|)(z+\theta)))-\lbb\alpha^2(z+\theta)\vsp
\qquad-\lbb\alpha\exp(\alpha|x|)\wt b^*((z{+}\theta)\exp(-\alpha|x|))\!\(\dd\frac x{|x|}\cdot D_k\!\)\!\vsp
\qquad{+}\lbb\alpha\,{\rm div}\!\(\!(z{+}\theta)\dd\frac x{|x|}\) 
+\lambda\alpha\(\nabla(z+\theta)\cdot\dd\frac x{|x|}\)\vsp\qquad =\exp(\alpha|x|)f+\lambda\Delta(w\calx)\mbox{ on }B^c_R\bk\vsp
z=0\mbox{ on }\pp B^c_R.
\earr\hspace*{-8mm}
\end{equation}
We write \eqref{e6.13} in  operatorial form as
\begin{equation}\label{e6.14}
F(z)+\lbb A_0(z)+\lbb G(z)
=g_\lbb\mbox{ in }B^c_R,
\end{equation}
where $g_\lbb=\exp(\alpha|x|)f+\lambda\Delta(w\calx)
-\lbb\alpha\,{\rm div}\(\theta\,\frac{x}{|x|}\)
\in L^1(B^c_R)$ %\cap L^2(B^c_R)$ 
by \eqref{e6.8aaa}\break and the ope\-ra\-tors 
$A_0:H^1_0(B^c_R)\to H\1(B^c_R)$ (= dual space of $H^1_0(B^c_R)$),\sk\break $F:H^1_0(B^c_R)\to L^2(B^c_R)\subset H\1(B^c_R)$ and $G:H^1_0(B^c_R)\to L^2(B^c_R)\subset H\1(B^c_R)$\sk\ are defined by

\begin{equation}\label{e6.13b}
	\barr{rcl}
A_0(z)&=&-\Delta z,\
F(z)=\exp(\alpha|x|)\beta\1(\exp(-\alpha|x|)(z+\theta)),\vsp
G(z)&=&{\rm div}(\exp(\alpha|x|)D_k\wt b^*(\exp(-\alpha|x|)(z+\theta)))\vsp
&&- \alpha\exp(\alpha|x|)\wt b^* ((z+\theta)\exp(-\alpha|x|))\(\dd\frac x{|x|}\cdot D_k(x)\)\\
&&+\alpha\,{\rm div}\(z\,\dd\frac x{|x|}\)
-\alpha^2(z+\theta)+\alpha\(\nabla(z+\theta)\cdot\dd\frac x{|x|}\).\earr\end{equation}
It is easily seen that $A_0$, $F$ and $G$ are continuous and
$$\barr{l}
{}_{H\1(B^c_1)} (F(z){-}F(\bar z),z{-}\bar z)_{\!H^1(B^c_R)}
\ge(\bar\alpha_1)^{-1}|z{-}\bar z|^2_2,\, \ff z,\bar z\in L^2(B^c_R),\vsp 
{}_{H\1(B^c_R)}(G(z){-}G(\bar z),z{-}\bar z)_{H^1(B^c_R)}
\ge
-\alpha\(\alpha_2|D_k|_\9\,\frac{\alpha^*_1}{\bar\alpha_1}+\alpha\)
|z-\bar z|^2_2\vsp 
\hfill
-\(\alpha_2|D_k|_\9\,\frac{\alpha^*_1}{\bar\alpha_1}+2\alpha\)
|\nabla(z-\bar z)|_2|z-\bar z|_2,\ \ff z,\bar z\in H^1_0(B^c_R).\earr$$
Then, by the Minty--Browder theorem
it follows that, for $0<\lbb<\lbb_0$ with $\lbb_0$ sufficiently small, the operator $F+\lambda A_0+\lambda G$ is surjective and injective. 
Therefore, equation \eqref{e6.14} has a unique solution $z\in H^1_0(B^c_R)$. 
We also note that by \eqref{e6.13b} we have $G(z)\in L^2(B^c_R)$ (see \eqref{e6.8'}) and that, since also $F(z),g_\lbb\in L^2(B^c_R)$, we additionally have $z\in H^2(B^c_R).$

We have, therefore, shown that \eqref{e6.10} has a unique solution $w^*\in H^1(B^c_R)$ such that $w^*=w$ on $\pp B^c_R$, where $w=\exp(\alpha|x|)v=\exp(\alpha|x|)\beta(u_f).$

Let us show now that $w^*\in L^1(B^c_R)$, equivalently, $z\in L^1(B^c_R)$. To this purpose, we multiply \eqref{e6.14} by $\calx_\delta(z+\theta)$, where $\calx_\delta$ is the function $\calx_\delta(r)=\frac r\delta$ if $r\in[0,\delta]$, $\calx_\delta(r)=1$ if $r\ge\delta$.

Let $E_\delta=\{x\in B^c_R;\,|z(x)+\theta(x)|\ge\delta\}$. Taking into account that $m(E_\delta)\le\delta^{-2}|z+\theta|^2_2$ ($m$ is the Lebesgue measure), we infer that $\calx_\delta(z+\theta)\in L^2$. We have also that $\nabla\calx_\delta(z+\theta)=\calx'_\delta(z+\theta)\nabla (z+\theta)$ and, therefore, $\calx_\delta(z+\theta)\in H^1(B^c_R)$. This yields
$$\barr{ll}
\dd-\int_{B^c_R}\!\!A_0(z)\calx_\delta(z+\theta)dx=\dd-\int_{B^c_R}\calx'_\delta(z+\theta)|\nabla (z+\theta)|^2dx\vsp 
\qquad+\dd\int_{B^c_R}\Delta\theta\calx_\delta(z+\theta)dx
 +\dd\int_{\pp B^c_R}\frac{\pp}{\pp n}(z+\theta)\calx_\delta(z+\theta)\pp S_R.\earr$$
{We note that, since $z,\theta\in H^2_{\rm loc}(B^c_R)$, $\Delta\theta\in L^1(B^c_R)$, $\frac\pp{\pp n}(z+\theta)\in L^2(\pp B^c_R)$, and so, the last integral is well defined. Moreover, by \eqref{e6.13} it follows that, for $0<\lbb\le\lbb_0$ sufficiently small, $w^*=z+\theta\ge0$, a.e. on $B^c_R$,} 
and so, by \eqref{e6.13b} and \eqref{e4.2}  we get %(because $z,\theta\ge0$, a.e. on $B^c_r$ and $\Delta\theta\in L^1(B^c_R)$)
\begin{equation}\label{e6.14a}
\barr{ll}
\dd\int_{B^c_R}F(z)\calx_\delta(z+\theta)dx 
\le-\lbb\dd\int_{B^c_R}G(z)\calx_\delta(z+\theta)dx\vsp
\quad\dd
+\dd\int_{B^c_R}g_\lbb\calx_\delta(z+\theta)dx 
{+C_1}\le-\dd2\alpha\lbb\int_{B^c_R}
\(\nabla z\cdot\frac z{|x|}\)
\calx_\delta(z+\theta)dx\vsp
\quad +\alpha^2\lbb\dd\int_{B^c_R}{(z+\theta)}\calx_\delta(z+\theta)dx+I_\delta+C_1,\earr
\end{equation}where $C_1$ is independent of $\lbb\in(0,\lbb_0)$ and $\delta$,  and
$$I_\delta=\lbb\int_\rrd\exp(\alpha|x|)\wt b^*(\exp(-\alpha|x|){)}(z+\theta)D_k\cdot\nabla(z+\theta)\calx'_\delta(z+\theta)dz.$$
Since $D_k\in L^2(\rrd;\rrd)$ and $\nabla (z+\theta)\in L^2$, while $|\wt b^*(r)|\le C|r|$, we see that 
\begin{equation}\label{e6.16b}
\lim_{\delta\to0} I_\delta=0.
\end{equation}
Next, we have
\begin{equation}\label{e6.15}
\hspace*{-4mm}\barr{ll}
-2\alpha\lbb\dd\int_{B^c_R} 
\nabla (z+\theta)\cdot\frac x{|x|}\,
 \calx_\delta(z+\theta)dx+\alpha^2\lbb\dd\int_{B^c_R}(z+\theta)
 \calx_\delta(z+\theta)dx\\
 \qquad=-2\alpha\lbb\dd\int_{B^c_R}
\nabla j_\delta(z+\theta)\cdot\frac x{|x|}\,dx+
\alpha^2\lbb\dd\int_{B^c_R}(z+\theta)
\calx_\delta(z+\theta)dx\\
\qquad=\alpha^2\lbb\dd\int_{B^c_R}(z+\theta)\calx_\delta(z+\theta)dx+
2\alpha\lbb(d-1)\dd\int_{B^c_R}
\frac{j_\delta(z+\theta)}{|x|}\,dx \vsp
\qquad\le2\alpha^2\lbb\dd\int_{B^c_R}j_\delta(z+\theta)dx
+\alpha^2\lbb\dd\int_{B^c_R}(z+\theta)
\calx_\delta(z+\theta)dx\\
\qquad\le3\alpha^2\lbb\dd\int_{B^c_R}(z+\theta)\calx_\delta(z+\theta)dx,\earr
\end{equation}where $j_\delta(r)=\!\int^r_0\calx_\delta(s)ds, \,\ff r\in\rr$. (We note that, since $m (E_\delta)  \le\delta^{-2}|z+\theta|^2_2$,\sk\break it follows that $j_\delta(z+\theta),(z+\theta)\calx_\delta(z+\theta)\in L^1(B^c_R)$.) 

We also have
{$$\dd\int_{B^c_R}F(z)\calx_\delta(z+\theta)dx
%\ge\dd\int_{B^c_R}\exp(\alpha|x|)\beta\1(\exp(-\alpha|x|)\calx_\delta(z+\theta)z\,dx-C_2|\theta|_1\\ 
\ge(\alpha^*_1)\1\dd\int_{B^c_R}(z+\theta)\calx_\delta(z+\theta)dx.$$}
Then, by \eqref{e6.14a} and \eqref{e6.15}, we get
$$(\alpha^*_1)\1\dd\int_{B^c_R} (z{+}\theta)\calx_\delta(z{+}\theta)dx\le
3\alpha^2\lbb \dd\int_{B^c_R} (z{+}\theta)\calx_\delta(z{+}\theta)dx+C_1+|I_\delta|$$
and, therefore,
 $$\barr{ll}
\dd\int_{B^c_R} j_\delta(z+\theta)dx
\!\!\!&\le
 \dd\int_{B^c_R} (z+\theta)\calx_\delta(z+\theta)dx\vsp&\le
((\alpha^*_1)\1-3\alpha^2\lbb)\1
(C_1+|I_\delta|)\le C_3,\   \ff\lbb\in(0,(3\alpha^2\alpha^*_1)\1),\earr$$ 
where $C_3$ is independent of $\delta,k$ and $\lbb$. Then, since $\theta\in L^1(B^c_R)$, letting $\delta\to0$, we infer by \eqref{e6.16b} and Fatou's lemma that ${z_k}=z\in L^1(B^c_R)$, and 
\begin{equation}
\label{e6.16a}
\int_{B^c_R}|z_k|dx\le C_4,
\end{equation} where $C_4$ is independent of $k$. 
Then, letting $k\to\9$ in \eqref{e6.16a}, we get {that $z\in L^1(B^c_R)$, and hence, $w^*\in L^1(B^c_R)$.} 

We set $v^*=\exp(-\alpha|x|)w^*$ and get by \eqref{e6.10}  that
\begin{equation}\label{e6.13a}
	\barr{ll}
	\beta\1(v^*)-\lbb\Delta v^*+\lbb\,{\rm div}(D\wt b^*(v^*))=f&\mbox{ in }B^c_R\vsp
	v^*=v&\mbox{ on }\pp B^c_R.\earr\end{equation}
Moreover, $v^*,\beta\1(v^*)\in H^1(B^c_R)$ and, therefore, $v-v^*,\beta\1(v)-\beta\1(v^*)\in H^1_0(B^c_R)$. Then, subtracting equations {\eqref{e6.9b}}, \eqref{e6.13a}, multiplying by $v-v^*$ and integrating on $B^c_R$, we get {by (i)}
$$\barr{l}
{\alpha^*_1}\|{v^*-v}\|^2_{L^2(B^c_R)}+\lbb\|\nabla(v^*-v)\|^2_{L^2(B^c_R)}\vsp
\qquad\le\lbb|D|_\9\|\wt b^*(v^*)-\wt b^*(v)\|_{L^2(B^c_R)}\|\nabla(v^*-v)\|_{L^2(B^c_R)}\earr$$
and, therefore, by (i)--(iii) it follows that
$\|v^*-v\|_{L^2(B^c_R)}=0
$ for $0<\lbb\le\lbb_0$ with $\lbb_0$ sufficiently small. Hence, $w^*=w$ on $B^c_R$ {and that $w\in L^1(B^c_R)$, which by \eqref{e5.10a} implies \eqref{e6.7}.} 
\end{proof}

\end{document}